\documentclass[11pt]{amsart}

\usepackage[utf8]{inputenc}
\usepackage[T1]{fontenc}
\usepackage{lmodern}
\usepackage[expansion=false]{microtype}
\usepackage{amsmath,amssymb,amsthm,mathtools}
\usepackage{eucal}
\usepackage{mathrsfs}
\usepackage{comment}
\usepackage[centering,bottom=3cm,margin=2.7cm,top=3cm]{geometry}
\usepackage{enumitem}
\usepackage{capt-of}
\setlist[enumerate]{label=\textup{(\roman*)},leftmargin=2.2em,itemsep=3pt,topsep=5pt}
\usepackage{tikz}
\usetikzlibrary{cd}
\usepackage{xcolor}
\usepackage{hyperref}
\usepackage[capitalise,noabbrev]{cleveref}
\usepackage{aliascnt}
\usepackage{etoolbox}
\makeatletter
\@ifpackagelater{cleveref}{2014/01/01}{}{%
  \pretocmd{\cref@thmoptarg}{\let\dth@counter\@empty}{}{}%
}
\makeatother
\crefformat{section}{\S#2#1#3}
\Crefformat{section}{\S#2#1#3}
\crefmultiformat{section}{\S\S#2#1#3}{ and~#2#1#3}{, #2#1#3}{ and~#2#1#3}
\Crefmultiformat{section}{\S\S#2#1#3}{ and~#2#1#3}{, #2#1#3}{ and~#2#1#3}
\crefrangeformat{section}{\S\S#3#1#4--#5#2#6}
\Crefrangeformat{section}{\S\S#3#1#4--#5#2#6}
\crefformat{subsection}{\S#2#1#3}
\Crefformat{subsection}{\S#2#1#3}
\crefmultiformat{subsection}{\S\S#2#1#3}{ and~#2#1#3}{, #2#1#3}{ and~#2#1#3}
\Crefmultiformat{subsection}{\S\S#2#1#3}{ and~#2#1#3}{, #2#1#3}{ and~#2#1#3}
\crefrangeformat{subsection}{\S\S#3#1#4--#5#2#6}
\Crefrangeformat{subsection}{\S\S#3#1#4--#5#2#6}
\crefformat{subsubsection}{\S#2#1#3}
\Crefformat{subsubsection}{\S#2#1#3}
\crefmultiformat{subsubsection}{\S\S#2#1#3}{ and~#2#1#3}{, #2#1#3}{ and~#2#1#3}
\Crefmultiformat{subsubsection}{\S\S#2#1#3}{ and~#2#1#3}{, #2#1#3}{ and~#2#1#3}
\crefrangeformat{subsubsection}{\S\S#3#1#4--#5#2#6}
\Crefrangeformat{subsubsection}{\S\S#3#1#4--#5#2#6}

\newcommand\myshade{85}
\definecolor{linkblue}{RGB}{25,56,96}
\definecolor{mylinkcolor}{HTML}{B000C8}
\definecolor{mycitecolor}{HTML}{24543A}
\colorlet{myurlcolor}{linkblue}
\hypersetup{
  linkcolor  = mylinkcolor,
  citecolor  = mycitecolor,
  urlcolor   = myurlcolor!\myshade!black,
  colorlinks = true,
}

\allowdisplaybreaks[1]

\newcommand{\ssec}{\subsection}
\newcommand{\sssec}{\subsubsection}

\theoremstyle{plain}
\newaliascnt{theorem}{subsubsection}
\newtheorem{theorem}[theorem]{Theorem}
\aliascntresetthe{theorem}
\newaliascnt{lemma}{subsubsection}
\newtheorem{lemma}[lemma]{Lemma}
\aliascntresetthe{lemma}
\newaliascnt{proposition}{subsubsection}
\newtheorem{proposition}[proposition]{Proposition}
\aliascntresetthe{proposition}
\newaliascnt{corollary}{subsubsection}
\newtheorem{corollary}[corollary]{Corollary}
\aliascntresetthe{corollary}
\theoremstyle{definition}
\newaliascnt{definition}{subsubsection}

\aliascntresetthe{definition}
\newaliascnt{example}{subsubsection}
\newtheorem{example}[example]{Example}
\aliascntresetthe{example}
\theoremstyle{remark}
\newaliascnt{remark}{subsubsection}
\newtheorem{remark}[remark]{Remark}
\aliascntresetthe{remark}

\newcommand{\bbA}{\mathbb{A}}

\newcommand{\bbD}{\mathbb{D}}
\newcommand{\bbP}{\mathbb{P}}
\newcommand{\bbR}{\mathbb{R}}
\newcommand{\bbS}{\mathbb{S}}
\newcommand{\bbZ}{\mathbb{Z}}
\newcommand{\ccC}{\mathcal{C}}
\newcommand{\ccE}{\mathcal{E}}

\newcommand{\ccL}{\mathcal{L}}

\newcommand{\ccX}{\mathcal{X}}
\newcommand{\ccY}{\mathcal{Y}}

\newcommand{\ccM}{\mathcal{M}}
\newcommand{\ccN}{\mathcal{N}}
\newcommand{\ccO}{\mathcal{O}}

\newcommand{\Pone}{\bbP^1}
\newcommand{\dbar}{\bar\partial}
\DeclareMathOperator{\Hol}{Hol}
\DeclareMathOperator{\Mor}{Mor}
\DeclareMathOperator{\ev}{ev}

\DeclareMathOperator*{\hocolim}{hocolim}
\renewcommand{\setminus}{\smallsetminus}
\renewcommand{\subset}{\subseteq}

\newcommand{\dd}{\mathrm d}
\newcommand{\Shol}{S_{\mathrm{hol}}}
\newcommand{\Stop}{S_{\mathrm{top}}}

\DeclareMathOperator{\Top}{Top}
\DeclareMathOperator{\Graft}{Graft}

\title[Stability for holomorphic spheres]{Stability for holomorphic spheres in rationally connected varieties}
\author{Dario Beraldo}
\date{\today}

\begin{document}
\begin{abstract}
Let $X$ be a smooth projective rationally connected complex variety
of positive dimension and $x$ a very general point of $X$. We prove
that the space of holomorphic maps $\Pone\to X$ sending $0$ to $x$
becomes weakly homotopy equivalent to $\Omega^2X$ after stabilization by a
suitable very free sphere. The comparison holds also with any
prescribed value at $\infty$, so that evaluation at $\infty$ on the stabilized space is a quasifibration. The combination of these two statements gives a version of the conjecture of Cohen--Jones--Segal for maps from a single sphere.
\end{abstract}
\maketitle
%\tableofcontents

\section{Introduction}\label{sec:introduction}

\ssec{Holomorphic and continuous spheres}\label{intro:spaces}

\sssec{}

Let $X$ be a smooth projective complex variety and $x$ a point of
$X$. Consider the spaces
$$
\Hol_x
:=
\{f\colon\Pone\to X\text{ holomorphic}\mid f(0)=x\}
$$
$$
\Top_x
:=
\{f\colon\Pone\to X\text{ continuous}\mid f(0)=x\},
$$
both with the compact-open topology. The first space is a countable
disjoint union of quasi-projective varieties, one for each degree, with degrees relative to a fixed projective embedding of $X$. The second is a model for the double loop space
$\Omega^2X$. The \emph{class} of a sphere $f\in\Top_x$ is
$[f]:=f_*[\Pone]\in H_2(X,\bbZ)$, and its degree is the intersection
number of $[f]$ with a hyperplane.

\sssec{}

For $y \in X$, we define $\Hol_{x,y}$ and $\Top_{x,y}$ by further requiring that
$f(\infty)=y$. In this paper we ask to what extent the inclusions
$$
\Hol_x
\hookrightarrow
\Top_x
$$
$$
\Hol_{x,y}
\hookrightarrow
\Top_{x,y}
$$
are (or, rather, can be made into) weak homotopy equivalences.

\begin{example}\label{intro:segal}

For $X=\bbP^n$, Segal proved that the inclusion $\Hol_x^d \hookrightarrow \Top^d_x$ (with $d$ indicating the degree with respect to $\ccO(1)$) is a
homotopy equivalence up to dimension $d(2n-1)$, see \cite[\S1]{Segal}.
That is, it induces isomorphisms on $\pi_k$ for $k<d(2n-1)$ and a
surjection for $k=d(2n-1)$. Thus for each $k$ the inclusion induces
an isomorphism on $\pi_k$ in all sufficiently large degrees.

Results of this kind, in homology or in homotopy and in a range that grows with the multidegree, are also known for Grassmannians
\cite{Kirwan,MannMilgram}, for generalized flag manifolds \cite{BHMM},
following a result of Gravesen \cite{Gravesen}, and for toric
varieties \cite{Guest}.
\end{example} 

\sssec{}

Given the above results, it is natural to ask whether similar conclusions hold for other Fano varieties, or for rationally connected varieties. The following example shows that this is too much to hope for. 

\begin{example}\label{intro:cubic}
Let $X\subset\bbP^4$ be a smooth cubic threefold, $x\in X$ a general point and $d \geq 1$ an integer, with degrees taken in $\bbP^4$.
Since
$\pi_2(X,x)\simeq H_2(X,\bbZ)\simeq\bbZ$, each $\Top_x^d$ is a connected component of $\Top_x$. On the other hand,
$\Hol_x^d$ is disconnected: each of the six lines through $x$ has trivial normal
bundle, so that the maps of degree $d$ onto it form a connected component of $\Hol_x$ by themselves.
\end{example}

\sssec{}\label{intro:CJS-conj}

In \cite{CJS}, Cohen, Jones and Segal proposed to compare the two
spaces after a stabilization procedure. They stabilize by chains of spheres. In this paper we use an analogue with a single sphere: we repeatedly glue a fixed holomorphic sphere, which raises the degree, and
pass to the homotopy colimit to obtain a space denoted $\Hol_x^+$. The details are below, in \cref{intro:stabilization}, and the comparison with \cite{CJS} is in \cref{intro:scope}.

In these terms, the two properties of $X$ that they introduced read as follows: 
\begin{itemize}
    \item 
    $X$ enjoys the \emph{stability
property} if $\Hol_x^+$ is naturally weakly homotopy
equivalent to $\Omega^2X$;
    \item 
$X$ enjoys the \emph{quasifibration
property}
   if the evaluation map $\ev_\infty: \Hol_x^+ \to X$ is a quasifibration, that is, if for every $y\in X$ the natural map from the fibre over $y$ to the homotopy fibre over $y$ is a weak homotopy equivalence.
\end{itemize}
For their own stabilization, they conjectured that the two corresponding properties are equivalent, see
\cite[Introduction, p. 3]{CJS}.
We prove that both
properties, in this single-sphere form, hold when $X$ is rationally connected and $x$ is very general, for a suitable choice of the sphere (\cref{intro:CJS}).

\ssec{Stabilization}\label{intro:stabilization}
Let us first define the stabilization procedures and the maps comparing the
homotopy colimits of the stabilized spaces.

\sssec{}\label{intro:free}

Let $X$ be a smooth projective complex variety. A map $f\colon\Pone\to X$ is said to be \emph{free} if $f^*T_X$ is
globally generated, and \emph{very free} if $f^*T_X$ is ample.
We say that $X$ is \emph{rationally connected} if two
general points of $X$ lie on a rational curve. Fano varieties are
rationally connected, by theorems of Campana and of Koll\'ar, Miyaoka
and Mori \cite[V.2.13]{Kollar}. A smooth projective variety is
rationally connected if and only if it admits a very free curve
\cite[IV.3.7]{Kollar}. We use rational connectedness only through two
of its consequences: $X$ is simply connected (\cref{pre:rc}), and it
carries a suitable family of very free curves (\cref{stab:family}).

\sssec{}\label{intro:x}
From now on, let $X$ be rationally connected and of positive
dimension. A property holds for a \emph{very general} point of $X$ if
it holds outside a countable union of proper closed subvarieties. We
fix a very general point $x\in X$, satisfying the two properties listed in
\cref{stab:x}. The first property is that every rational curve through $x$ is
free \cite[II.3.11]{Kollar}: the reason for imposing it is that it allows us to define the stabilization operation $\Shol$. The second property is more technical and will be discussed later in this introduction (\cref{intro:M}).

\sssec{}\label{intro:gamma-def}\label{intro:T}

Fix a very free sphere $\gamma \in \Hol_{x,x}$, which we call the \emph{stabilizing sphere}.
We first use it to stabilize continuous spheres as follows. Given $f\in\Top_x$, we define $\Stop(f)$ by attaching $\gamma$ to the left of $f$. Namely we glue the point $\infty$ of $\gamma$ to the point $0$ of $f$. In coordinates, the circle $|z|=1$ divides $\Pone$ into two discs, and we
put $\gamma$ on the inner one and $f$ on the outer one. In formulas,
$$
\Stop
\colon
\Top_x
\longrightarrow
\Top_x,
$$
$$
\Stop(f)(re^{i\vartheta})
=
\begin{cases}
\gamma
\bigl(
\tfrac{r}{1-r}e^{i\vartheta}
\bigr)
&\text{for }r\le1,
\\[2mm]
f
\bigl(
(r-1)e^{i\vartheta}
\bigr)
&\text{for }r\ge1.
\end{cases}
$$
At $r=1$ both formulas give $x$, since $\gamma(\infty)=x=f(0)$. 

\sssec{}\label{intro:S}
For $f\in\Hol_x$, we attach $\gamma$ in the same way and then smooth out
the result. Since $f$
is free (by the choice of $x$) and $\gamma$ is very free, the
deformation criterion of \cref{pre:criterion} shows that this map from
a chain of two spheres can be smoothed to a map from $\Pone$, keeping
the value $x$ at the point $0$ of $\gamma$ and the value $f(\infty)$ at
the point $\infty$ of $f$. This smoothing forms a one-parameter family,
with the chain at parameter zero. Taking the parameter positive and
below a bound depending continuously on $f$ yields
$$
\Shol
\colon
\Hol_x
\longrightarrow
\Hol_x,
$$
well-defined up to homotopy. See
\cref{stab:choices,stab:choices-indep,stab:S-def} for the details. Like
$\Stop$, it preserves the value at $\infty$ and adds
$[\gamma]$ to the class of a sphere.

\sssec{}\label{intro:hocolim}
Put
$$
\Hol_x^+
:=
\hocolim
\bigl(
\Hol_x
\xrightarrow{\ \Shol\ }
\Hol_x
\xrightarrow{\ \Shol\ }
\cdots
\bigr)
$$
$$
\Top_x^+
:=
\hocolim
\bigl(
\Top_x
\xrightarrow{\ \Stop\ }
\Top_x
\xrightarrow{\ \Stop\ }
\cdots
\bigr),
$$
and define $\Hol_{x,y}^+$ and $\Top_{x,y}^+$ in the same way. The latter makes sense since both stabilizations preserve the value at $\infty$.

We omit $\gamma$ from the notation, although both stabilizations
depend on it. From \cref{intro:poles} on, $\gamma$ is the sphere fixed
there. When a point-set model of these homotopy colimits is needed, as
in \cref{intro:quasifibration}, we use the mapping telescope.

\sssec{}\label{intro:comparison-maps}
Now observe that $\Stop$ is a homotopy equivalence, so that 
$\Top_x\to\Top_x^+$ is a weak homotopy equivalence.
By \cref{stab:comparison}, the inclusion $\Hol_x \hookrightarrow \Top_x$ intertwines $\Shol$ and $\Stop$ up to a homotopy,
preserving the value at $\infty$. We thus obtain the comparison
maps
\begin{equation}\label{intro:comparison}
\begin{gathered}
\Hol_x^+
\longrightarrow
\Top_x^+
\xleftarrow{\ \sim\ }
\Top_x,
\\
\Hol_{x,y}^+
\longrightarrow
\Top_{x,y}^+
\xleftarrow{\ \sim\ }
\Top_{x,y}.
\end{gathered}
\end{equation}

\ssec{The main result}\label{intro:honest}

We can now state our main theorem. The result will come with two corollaries that we find interesting in their own right.

\begin{theorem}\label{thm:honest}
Let $X$ be a smooth projective rationally connected complex variety of
positive dimension and $x\in X$ a very general point, as in
\cref{intro:x}. There exists a very free $\gamma\in\Hol_{x,x}$ such
that the induced maps
$$
\Hol_x^+
\longrightarrow
\Top_x^+
$$
$$
\Hol_{x,y}^+
\longrightarrow
\Top_{x,y}^+
$$
as in \eqref{intro:comparison} are weak homotopy equivalences for every
$y\in X$.
\end{theorem}

\begin{example}\label{intro:blowup}

The choice of $\gamma$ is delicate and it will be discussed in \cref{intro:poles}.
For now, we point out that not every choice of a very free $\gamma$ works. Let $X$ be the blow-up of $\bbP^2$
at a point, with exceptional curve $E$.
Take for $\gamma$ a double cover of the strict transform of a line through $x$ that misses $E$, with $0$ and $\infty$ both sent to $x$. Then $\gamma$ is very free, and $[\gamma]\cdot E = 0$.
Every holomorphic sphere through $x$
has nonnegative intersection with $E$, since $x\notin E$, and
stabilization by $\gamma$ does not change this intersection. So
$\Hol_x^+$ misses the components of $\Top_x^+$ whose classes have
negative intersection with $E$, such as the class of $E$. 
\end{example}

\sssec{}\label{intro:CJS}

In the terms of \cref{intro:CJS-conj}, the first assertion of \cref{thm:honest} is the stability property. Together with the second assertion, it gives the quasifibration property.

\begin{corollary}\label{intro:quasifibration}
In the situation of \cref{thm:honest}, evaluation at $\infty$ on the
mapping telescope $\Hol_x^+\to X$ is a quasifibration.
\end{corollary}

\sssec{}\label{intro:history}

The second corollary concerns curve classes. It has been asked whether
$H_2(X,\bbZ)$ is generated by the classes of rational curves, see
\cite[Question~1.1]{TZ}. Voisin showed that every class in
$H_2(X,\bbZ)$ is the class of an algebraic one-cycle, assuming the
Tate conjecture for surfaces over finite fields
\cite[Theorem~1.6]{Voisin}. Recently Hu and Wu answered the question
affirmatively \cite[Theorem~1.1]{HW}, see also
\cite[Theorem~1.1]{HW2} and Tian and Xu \cite[Corollary~1.8]{TX}. The
second assertion of the following corollary is the statement of Hu and
Wu, which we reprove; see \cref{intro:status} for the relation with their proof. Once generation is known, smoothing combs of very free curves gives a class that, when added sufficiently many times to any given
class, yields the class of a single very free sphere; compare the proof of \cite[Lemma~3.3]{TX}. The first assertion of the corollary says that we can take the class of the stabilizing sphere of \cref{thm:honest}.

\begin{corollary}\label{intro:classes}
In the situation of \cref{thm:honest}, let $\beta\in H_2(X,\bbZ)$. For
all large $j$ and every $y\in X$, there is a very free sphere in $\Hol_{x,y}$ of class $\beta+j[\gamma]$. In particular, $H_2(X,\bbZ)$ is
generated by the classes of rational curves.
\end{corollary}

Both corollaries are proved in \cref{rep:deduce}, after \cref{thm:honest}.

\begin{remark}\label{intro:scope}
Let us further compare \cref{thm:honest} with \cite{CJS} and with earlier results.
\begin{itemize}
\item Cohen, Jones and Segal define their stabilization using
chains of spheres \cite[Definition~4]{CJS}. They also consider
gluing two maps from a single sphere to obtain a third
\cite[Introduction, p.~2]{CJS}, and our $\Shol$ is a gluing of this
kind with the first map fixed. The comparison with the homotopy colimits 
of chains of spheres is a separate question, which we do not address here.
\item In \cite{CJS} the target is symplectic and satisfies the
positivity condition of \cite[Definition~1]{CJS}. We work with
projective varieties and impose no positivity on $-K_X$.
\item For the classical cases of stability see \cref{intro:segal} and
\cite{CJS}. For a homological stable range in a cone of classes on
quartic del Pezzo surfaces, see \cite[Theorem~1.8]{DLTT}.
\end{itemize}
\end{remark}

\ssec{Relative holomorphic replacement}\label{intro:poles}

We will deduce \cref{thm:honest} from a statement about compact
families of spheres. To formulate it, let us first choose the sphere
by which we stabilize.

\sssec{}\label{intro:M}

By \cref{stab:family}, the variety of very free maps $\Pone\to X$
has an irreducible component $\ccM$ with the following properties.
Writing
$$
\ccM_y:=\{g\in\ccM\mid g(0)=y\},
$$
we have
\begin{itemize}
\item $\ccM_y$ is nonempty for every $y\in X$,
\item $\ccM_y$ is irreducible for every $y$ in a dense Zariski open
subset $U\subset X$.
\end{itemize}
We call the points of $\ccM$ the \emph{curves of $\ccM$}.
The second condition on $x$ alluded to in \cref{intro:x} is that
$x\in U$.

\sssec{}\label{intro:gamma}

Choose $h\in\ccM_x$. In general $h(\infty)\ne x$, so $h$ does
not belong to $\Hol_{x,x}$. We put
$$
\gamma(u)
:=
h\left(\frac{u}{(u-1)^2}\right).
$$
Thus $\gamma$ is very free and belongs to $\Hol_{x,x}$.
The reason for the choice of ${u}/{(u-1)^2}$ will appear in the proof of \cref{stab:iterate}.
All the curves of $\ccM$ have class $[h]$, since $\ccM$ is
irreducible, and $[\gamma]=2[h]$. Unlike the sphere of
\cref{intro:blowup}, $\gamma$ has positive intersection with every
nonzero effective divisor.\footnote{Indeed, let $y$ be a point of
the divisor. By the first property of $\ccM$ and the smoothness of
$(\ev_0,\ev_\infty)$ (\cref{stab:V}), the values at $\infty$ of
the curves of $\ccM_y$ fill a nonempty open subset of $X$. Thus one
of these curves meets the divisor without being contained in it.}

\medskip

From now on, $\Shol$ and $\Stop$ denote the stabilizations by this
$\gamma$.

\begin{proposition}[Relative holomorphic replacement]\label{rep:main}
Let $P$ be a compact manifold with boundary $A$, possibly empty, and
let $s\colon P\to\Top_x$ be a family of continuous spheres that is
holomorphic on $A$. Then there exist $N\ge0$ and a family of
holomorphic spheres $f\colon P\to\Hol_x$ such that both triangles in
$$
\begin{tikzcd}[column sep=large]
A
\arrow[r, "\Shol^N\circ s|_A"]
\arrow[d, hook]
&
\Hol_x
\arrow[d, hook]
\\
P
\arrow[r, "\Stop^N\circ s"']
\arrow[ur, dashed, "f" description]
&
\Top_x
\end{tikzcd}
$$
commute up to homotopies preserving the value at $\infty$.
\end{proposition}

\begin{remark}
When $A$ is empty, the assertion is simply that some stabilization
of the given family is homotopic to a family of holomorphic spheres,
keeping the values at $\infty$. When $A$ is nonempty, we ask in
addition that, over $A$, the new family be obtained from the original
one by the same number of holomorphic stabilizations, up to homotopy
through holomorphic spheres.

In \cref{rep:deduce} we use the lower triangle for
$(P,A)=(\bbS^k,\varnothing)$ and the upper triangle for
$(P,A)=(\bbD^{k+1},\bbS^k)$.
\end{remark}

\ssec{The case of a single sphere}\label{intro:structure}

As a warm-up, let us outline the proof of \cref{rep:main} when $P$ is a
point. Given $s\in\Top_{x,y}$, we want to join $\Stop^Ns$ to a
holomorphic sphere within $\Top_{x,y}$, for some $N\ge0$. Since $X$ is
simply connected (\cref{pre:rc}), the path components of $\Top_{x,y}$
are classified by the homology class in $H_2(X,\bbZ)$, so it suffices to
find a sphere in $\Hol_{x,y}$ of class $[s]+N[\gamma]$. As shown in
\cref{rep:analytic}, we may assume that $s$ is smooth; the idea is then
to modify $s$ on many small discs so as to cancel $\dbar s$.

\sssec{}\label{intro:graft}\label{intro:comb}

Let $c\in\Pone\setminus\{0,\infty\}$ and let $\zeta$ be a coordinate
centred at $c$. A \emph{bubble} at $c$ is a holomorphic map
$G\colon\Pone\to X$ with $G(0)=s(c)$. To \emph{graft} $G$ onto $s$ on
the disc $\Delta=\{|\zeta|\le R\}$ of small radius $R$, we define a new
sphere $F$ by
$$
F(\zeta)=
\begin{cases}
G(R^2/\zeta)&\text{for }|\zeta|\le R/2,\\
s(\zeta)&\text{for }|\zeta|\ge R,
\end{cases}
$$
and interpolate between the two on the annulus $R/2\le|\zeta|\le R$ inside
a chart of $X$ centred at $s(c)$. The grafted sphere $F$ has class $[s]+[G]$.

\sssec{}\label{intro:residue}

Let us compute how grafting changes $\dbar s$. On the inner disc
$|\zeta|\le R/2$ the map $F$ is holomorphic, while on the annulus Stokes'
formula in the chart at $s(c)$ gives
$$
\int_{R/2\le|\zeta|\le R}\partial_{\bar\zeta}F\,\dd^2\zeta
=
\frac1{2i}\oint_{|\zeta|=R}s\,\dd\zeta
-
\frac1{2i}\oint_{|\zeta|=R/2}G(R^2/\zeta)\,\dd\zeta .
$$
The first contour integral equals $\int_\Delta\partial_{\bar\zeta}s\,\dd^2\zeta$,
and the second equals $\pi R^2G'(0)$ by the residue theorem, since
$G(R^2/\zeta)=s(c)+G'(0)R^2/\zeta+\cdots$. Writing
$e:=\partial_{\bar\zeta}F-\partial_{\bar\zeta}s$ on $\Delta$, we get
$\int_\Delta e\,\dd^2\zeta=-\pi R^2G'(0)$. Since $e=O(1)$ uniformly
in $R$, testing against any smooth function $\omega$ on $\Delta$, for
which $\omega-\omega(c)=O(R)$, gives
$$
\int_\Delta \omega e\,\dd^2\zeta
=
-\pi R^2\omega(c)G'(0)
+
\int_\Delta (\omega-\omega(c))e\,\dd^2\zeta
=
-\pi R^2\omega(c)G'(0)+O(R^3)
$$
(\cref{solve:moment}).

\sssec{}\label{intro:cancel}

Now take a fine grid of squares $K_i$ covering almost all of $\Pone$,
and write $a_i$ for the round area of $K_i$. In each square choose a
disc $\Delta_i$ around a point $c_i$, of radius
$$
R_i=\kappa\sqrt{a_i},
$$
where $\kappa>0$ is a fixed small constant, and choose a coordinate
$\zeta_i$ centred at $c_i$ in which the round area form at $c_i$ equals
$\dd^2\zeta_i$. To form a Riemann sum for $-\dbar s$, we want the bubble
$G_i$ grafted on $\Delta_i$ to contribute
$-a_i\,\partial_{\bar\zeta_i}s(c_i)\,\dd\bar\zeta_i\,\delta_{c_i}
=-a_i\,\dbar s(c_i)\,\delta_{c_i}$. Since $\pi R_i^2=\pi\kappa^2a_i$,
\cref{intro:residue} leads us to prescribe
$$
G_i'(0)=\lambda\,\partial_{\bar\zeta_i}s(c_i)
\qquad\text{with}\qquad
\lambda:=\frac{1}{\pi\kappa^2}.
$$
We call $\lambda$ the \emph{weight} of the bubble; note that it does not
depend on the grid.

\sssec{} 

Provided the bubbles $G_i$ stay in a compact family, $\dbar$ of the
grafted sphere is then small against every fixed smooth $(1,0)$-form,
although on the discs it remains only bounded. Indeed, on $\Delta_i$
such a form reads $\omega_i\,\dd\zeta_i$, and applying
\cref{intro:residue} to $\omega_i$ leaves errors summing to
$O(\sum_i R_i^3)$, which tends to zero as the grid is refined since
$\sum_i R_i^2$ is bounded and $\max_i R_i\to0$.

\sssec{}\label{intro:jet}

To realize these derivatives within the single class $[\gamma]=2[h]$,
pick $g_i\in\ccM_{s(c_i)}$ in a fixed compact subset of $\ccM$.
Deforming $g_i$ itself only gives derivatives near $g_i'(0)$, so we
pass instead to the double cover $G_i^0(w):=g_i(w^2)$, which has
derivative $0$ at $0$ (we call such a bubble \emph{neutral}). Since
$g_i$ is very free, small deformations of $G_i^0$ fixing $s(c_i)$
realize all small derivatives at $0$, and rescaling $w$ reaches any
prescribed derivative (\cref{bub:teeth}).

\sssec{}\label{intro:solve}\label{intro:cokernel}

The \emph{approximation lemma} (\cref{lem:approximation}) turns this weak cancellation of $\dbar$ into an
actual holomorphic sphere homotopic to the grafted one in $\Top_{x,y}$
(hence of class $[s]+N[\gamma]$, where $N$ is the number of squares).
We look for a small section $v$ of $s^*T_X$ vanishing at $0$ and
$\infty$. The $\dbar$-operator $D$ on such sections need not be onto.
We therefore let the first jets of the bubbles depend also on an
auxiliary variable $b$, the same for all the bubbles. This gives an
equation $Dv+Bb+\ccE(v,b)=0$, where the classes of the forms $Bb$ span
the cokernel of $D$ and the error tends weakly to zero, uniformly for
$(v,b)$ in a small ball. Applying a right inverse of $(v,b)\mapsto Dv+Bb$,
compact with values in a H\"older space, makes the error small in norm.
Since the error is holomorphic in $(v,b)$, Cauchy's estimate gives a
contraction on a smaller ball. See \cref{solve:outline} for the argument
in families.

\begin{remark}\label{intro:status}
The method has several precursors.
\begin{itemize}
\item Grafting rational curves goes back to Gournay
\cite[\S3.1]{Gournay}, who attributes the idea to Donaldson
\cite[\S3]{Donaldson}.
\item Setting up the equation on the fixed bundle $s^*T_X$ appears in \cite[\S4]{DGX}.
\item In \cite[Proposition~2.2]{HW2}, it is shown that a smooth sphere
$s$ becomes homotopic to a holomorphic one after grafting rational
curves, provided that $s^*T_X$ admits a holomorphic structure with
vanishing $H^1$.
\end{itemize}
Here $s$ is arbitrary, the values at $0$ and $\infty$ are kept fixed,
and the bubbles are obtained by deforming double covers of curves
of $\ccM$.
\end{remark}

\ssec{Families}\label{intro:families}

Let us now vary $s=s_p$ continuously with $p\in P$, assuming that $A$
is empty. We may take each $s_p$ real analytic (\cref{rep:analytic}).
The general case is treated in \cref{rep:proof-ssec}.

\sssec{}\label{intro:all}

In a square $K$ of the grid we must choose curves in $\ccM_{s_p(c)}$
continuously in $p$. Since $\ev_0\colon\ccM\to X$ is a smooth
surjection, such choices exist locally over a finite open cover
$V_1,\ldots,V_J$ of $P$, say $V_1,V_2$ for simplicity. We cannot average
two rational curves, so we use all of them at once (as in \cite{Ber}):
we place two disjoint discs in $K$, one for each $V_j$, and give their
bubbles weights $\lambda\varphi_1(p)$ and $\lambda\varphi_2(p)$ for a
partition of unity $\varphi_1,\varphi_2$ subordinate to $V_1,V_2$,
dividing the Riemann-sum contribution of $K$ between them.

As $p$ approaches the boundary of $V_1$, the weight $\lambda\varphi_1(p)$
drops to $0$, so the first bubble becomes the neutral bubble
$w\mapsto g(w^2)$ (\cref{intro:jet}): it no longer contributes to the
Riemann sum, yet it cannot simply be deleted without jumping in homology
class, and its curve $g$ is not defined outside $V_1$.

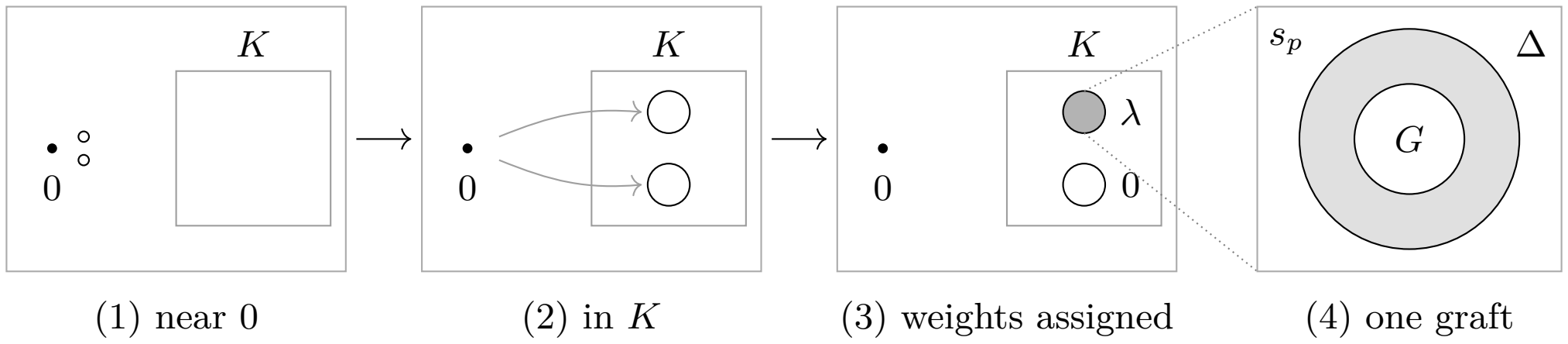
\begin{figure}[htbp]
\centering
\begin{tikzpicture}[x=1cm,y=1cm,every node/.style={font=\footnotesize}]
  % The same square and the same two discs in (1)--(3).
  \foreach \a in {0,3.55,7.10} {
    \begin{scope}[shift={(\a,0)}]
      \draw[gray!65] (-1.45,-1.13) rectangle (1.45,1.13);
      \draw[gray!75] (0,-.74) rectangle (1.32,.58);
      \node at (.66,.81) {$K$};
      \fill (-1.06,-.08) circle (1.2pt)
        node[below=3pt] {$0$};
    \end{scope}
  }
  \foreach \b in {1,-1} {
    \draw[fill=white] (-.79,{-.08+.10*\b}) circle (.045);
  }
  \draw[->] (1.54,0) -- (2.01,0);
  \begin{scope}[shift={(3.55,0)}]
    \foreach \b in {1,-1} {
      \draw[gray!75,->] (-.79,{-.08+.10*\b})
        to[out={22*\b},in={180-5*\b}] (.43,{-.08+.31*\b});
      \draw[fill=white] (.66,{-.08+.31*\b}) circle (.18);
    }
  \end{scope}
  \draw[->] (5.09,0) -- (5.56,0);
  \begin{scope}[shift={(7.10,0)}]
    \draw[fill=gray!60] (.66,.23) circle (.18);
    \draw[fill=white] (.66,-.39) circle (.18);
    \node at (1.06,.23) {$\lambda$};
    \node at (1.06,-.39) {$0$};
    \draw[densely dotted,gray] (.66,.41) -- (2.14,1.13);
    \draw[densely dotted,gray] (.66,.05) -- (2.14,-1.13);
  \end{scope}
  \begin{scope}[shift={(10.54,0)}]
    \draw[gray!65] (-1.30,-1.13) rectangle (1.30,1.13);
    \draw[fill=black!12] (0,0) circle (.94);
    \draw[fill=white] (0,0) circle (.47);
    \node at (0,0) {$G$};
    \node at (-1.05,.83) {$s_p$};
    \node at (1.04,.82) {$\Delta$};
  \end{scope}
  \node[align=center] at (0,-1.54) {(1) near $0$};
  \node[align=center] at (3.55,-1.54) {(2) in $K$};
  \node[align=center] at (7.10,-1.54) {(3) weights assigned};
  \node[align=center] at (10.54,-1.54) {(4) one graft};
\end{tikzpicture}
\caption{The two discs reserved for $K$ move out from near $0$ as $p$
enters $V_1$ or $V_2$, while their bubbles are neutral. Panel (3) shows
$\varphi_1(p)=1$, $\varphi_2(p)=0$; panel (4) shows the interpolation on
one disc.}
\label{fig:grid-movie}
\end{figure}

\sssec{}\label{intro:moving}\label{intro:lifting}

There is, however, one region of $\Pone$ where a neutral bubble is
defined globally for all $p\in P$, namely near $0$: since $s_p(0)=x$, a
fixed local section $y\mapsto h_y$ of $\ev_0$ near $x$ (with $h_x=h$)
defines $\eta_{s_p(c)}(w):=h_{s_p(c)}(w^2)$ for every $p$ whenever $c$
is close to $0$. Outside $V_j$ we therefore keep the $j$-th disc parked
at a small starting position near $0$ carrying $\eta_{s_p(c)}$; as $p$
enters $V_j$, the disc slides out along a radial arc $\rho$ to $K$ and
expands to its final radius before $\varphi_j(p)$ turns on, reversing
these steps before $p$ leaves $V_j$ (\cref{fig:grid-movie} and
\cref{disks:motion}). To carry a neutral bubble along $\rho$, we lift
the real-analytic path $s_p\circ\rho$ (which starts at $x\in U$ and
meets $X\setminus U$ only finitely often) piece by piece into $\ccM$,
patching consecutive local lifts at points in $U$ via paths in the
irreducible fibres $\ccM_y$ (\cref{disks:cover-ssec}); this is where the
second property of $\ccM$ is used, and the total number $N$ of bubbles
is constant across $P$.

\sssec{}\label{intro:triangles}

To obtain the lower triangle of \cref{rep:main}, we apply the
approximation lemma (\cref{lem:approximation}) in families, turn off all
weights, and slide all $N$ discs back to their starting positions near
$0$. Collapsing a small disc $D$ around $0$ containing them reduces the
map on $D$ to the constant $x$ with $N$ copies of $\eta_x$ grafted on
fixed discs (independent of $p$ and of class $N[\gamma]$), just like the
stabilizing part of $\Stop^Ns_p$. Since $X$ is simply connected, a
single homotopy on $D$ relative to $0$ and $\partial D$ identifies the
two for all $p$ (\cref{rep:proof-ssec}).

\ssec{Structure of the paper}\label{intro:guide}

The rest of the paper is organized as follows.
\begin{itemize}
\item In \cref{sec:prelim}, we recall the deformation theory we use and
define the small smoothings of a map from a nodal curve.
\item In \cref{sec:stab}, we obtain the family $\ccM$ and fix $x$
and $\gamma$. We then define $\Shol$, and show that attaching $N$
neutral bubbles near $0$ and smoothing gives $\Shol^N$
(\cref{stab:iterate}).
\item In \cref{sec:rep}, we prove \cref{rep:main} assuming the
approximation lemma (\cref{lem:approximation}), and deduce
\cref{thm:honest} and its corollaries (\cref{rep:deduce}).
\item In \cref{sec:analytic}, we prove the approximation lemma.
\end{itemize}

\ssec{Acknowledgements}

I thank Constantin Teleman for many stimulating discussions over the
years, and Graeme Segal for an illuminating conversation that freed me
from a misconception.

\smallskip 

I used AI for assistance with the standard functional analysis of \cref{sec:analytic}, as a simulated referee, to polish the
exposition, to search the literature, and to draw the figures.

\section{Preliminaries}\label{sec:prelim}

From now on $X$ is a smooth projective rationally connected complex
variety of positive dimension, endowed with a Hermitian metric. We
recall the deformation theory of maps from nodal curves that we use
(\cref{pre:background}) and define the small smoothings of such maps
(\cref{pre:smoothings}).

\ssec{Background}\label{pre:background}

\sssec{}\label{pre:free}\label{pre:rc}
Recall that, by \cite[Corollary~9.28]{Debarre}, the variety $X$ is simply connected.
For a map $f\colon\Pone\to X$, the bundle $f^*T_X$ is a sum of line
bundles $\ccO(a_i)$. The map is said to be free if all $a_i\ge0$, and very free if
all $a_i\ge1$ (\cref{intro:free}). In particular constant maps are free.
We write $\Hol_x^{\mathrm{vf}}$ for the open locus of very free maps
in $\Hol_x$ and $\ev_c$ for evaluation at $c\in\Pone$.

\sssec{}\label{pre:Mor}

Let $\ccC\to T$ be a projective flat family of nodal curves, with
fibres $C_t$. Denote by $\Mor_T(\ccC,X)$ the $T$-scheme parametrizing
pairs $(t,f)$ with $f\colon C_t\to X$. It is the open subscheme of graphs in the relative Hilbert scheme of $\ccC\times X$ over $T$
\cite[\S4.c]{FGA}.

The \emph{degree} of a map from a nodal curve is the sum of the degrees
on its components. It is locally constant on $\Mor_T(\ccC,X)$.

\begin{proposition}\label{pre:criterion}
Let $\Sigma$ be a relative effective Cartier divisor in the smooth
locus of $\ccC/T$, finite and flat over $T$, and let $(t,f)$ be a point
of $\Mor_T(\ccC,X)$ such that
\begin{equation}\label{pre:eq-vanishing}
H^1
(
C_t,
f^*T_X(-\Sigma)
)
=
0.
\end{equation}
Then the restriction morphism $\Mor_T(\ccC,X)\to\Mor_T(\Sigma,X)$ is
smooth at $(t,f)$.
\end{proposition}

\begin{proof}
This is \cite[Proposition~2.2 and the Note after it]{KolLocal}, applied to the pull-back of
$\ccC$ to $\Mor_T(\Sigma,X)$ and to the universal map on the pull-back
of $\Sigma$.
\end{proof}

We say that $f$ is \emph{unobstructed relative to $\Sigma$} if
\eqref{pre:eq-vanishing} holds. By semicontinuity this is an open
condition on $(t,f)$.

\begin{lemma}\label{pre:trees}
Let $f\colon C\to X$ be a map from a tree of rational curves, and let
$\Sigma$ consist of two distinct smooth points of $C$. Suppose that $f$
is free on every component of $C$ and very free on at least one
component of the chain joining the two points, that is, of the smallest
connected union of components containing both. Then $f$ is unobstructed
relative to $\Sigma$.
\end{lemma}

\begin{proof}
This follows from \cite[Lemma~2.4]{KolLocal}.    
\end{proof}

\sssec{}\label{pre:away}

Since the curve $C_t$ varies with $t$, there is no compact-open
topology on $\Mor_T(\ccC,X)$. We consider this space with its analytic
topology, and describe its convergent sequences. We will use this
description to check that maps from degenerating curves vary
continuously (\cref{stab:S-def,stab:bubbles-ssec,rep:proof-ssec}).

For $t_n\to t$, we say that maps
$F_n\colon C_{t_n}\to X$ \emph{converge away from the nodes} to
$F\colon C_t\to X$ if they converge uniformly on compact sets in local
analytic product charts of $\ccC/T$ covering the smooth locus of $C_t$,
that is, in charts $U\times V$ of $\ccC$ on which $\ccC\to T$ is the
projection to $U$. This is clearly independent of the charts.

\begin{lemma}\label{pre:convergence}\label{pre:topology}
In the situation of \cref{pre:away}, let $(t_n,F_n)$ and $(t,F)$ be points of $\Mor_T(\ccC,X)$ with
$t_n\to t$. Then $(t_n,F_n)$ converges to $(t,F)$ in $\Mor_T(\ccC,X)$
if and only if, for $n$ large, $F_n$ has the degree of $F$, and $F_n$
converges to $F$ away from the nodes. In particular, for maps from
$\Pone$ the analytic topology of the scheme of maps is the compact-open
topology.
\end{lemma}

\begin{proof}
With the product polarization on $\ccC\times X$ relative to $T$, the
Hilbert polynomial of a graph is locally determined by the degree, and
conversely. The direct implication is obvious. Conversely, the graphs of the $F_n$ eventually
have the Hilbert polynomial of the graph of $F$. By projectivity of the
relative Hilbert scheme \cite{FGA}, it suffices to show that every
limit of a subsequence is the graph of $F$. Such a limit contains the
graph of $F$, by convergence away from the nodes and since that graph
is reduced, so the two are equal.
\end{proof}

\ssec{Small smoothings}\label{pre:smoothings}
Let $f$ be a map from a nodal fibre of a family of curves whose general
fibre is $\Pone$. We want to deform $f$ to maps from the nearby fibres
$\Pone$, keeping its values at two marked points and depending
continuously on $f$, and we want the result to be unique up to homotopy.
Both follow from \cref{pre:criterion}.

\sssec{}\label{stab:setting}

Let $\ccC\to T$ be as in \cref{pre:Mor}, with $T$ a Zariski open subset
of $T'\times\bbA^r$ and $T'$ a smooth variety. We call the coordinates
$t_i$ on $\bbA^r$ the \emph{smoothing parameters}. Suppose that $\ccC$
maps to $\Pone\times T$ over $T$, isomorphically where all the $t_i$
are nonzero. Thus the fibres over such points are copies of $\Pone$. In
our examples $\ccC$ is obtained from $\Pone\times T$ by blowing up. The
factor $T'$ is needed only to move the points at which the bubbles are
attached, and the open subset only to keep these points distinct, both
in the proof of \cref{stab:iterate}.

Let $\Sigma$ consist of two disjoint sections of $\ccC\to T$, in its
smooth locus, lying over the points $0$ and $\infty$ of $\Pone$. We
call them the \emph{markings}. Thus $\Mor_T(\Sigma,X)=T\times X^2$. Let
$\ccN\subset\Mor_T(\ccC,X)$ be the open locus of the maps that are
unobstructed relative to $\Sigma$. By \cref{pre:criterion}, the map
$\Pi\colon\ccN\to T\times X^2$ recording the point of $T$ and the values
at the two markings is a submersion of complex manifolds. Recall now the following general lemma.

\begin{lemma}\label{stab:choices}
Let $\Pi\colon\ccN\to B$ be a submersion of manifolds.
\begin{enumerate}
\item There are an open neighbourhood $\Omega$ of the graph of $\Pi$ in
$\ccN\times B$ and a continuous map $\sigma\colon\Omega\to\ccN$ such that
$\Pi(\sigma(m,b))=b$ and $\sigma(m,\Pi(m))=m$.
\item There are an open neighbourhood $\Omega'$ of the diagonal in
$\ccN\times_B\ccN$ and a continuous map $\Omega'\times[0,1]\to\ccN$
that joins $m_0$ to $m_1$ by a path in their fibre of $\Pi$, for every
$(m_0,m_1)\in\Omega'$.
\end{enumerate}
\end{lemma}

\sssec{}\label{stab:smoothing}
Let us return now to the setting of \cref{stab:setting} and fix $\sigma$ as in \cref{stab:choices}, for each of our families. Let $m\in\ccN$ lie over a point of $T$ whose
smoothing parameters are real and nonnegative. A \emph{small smoothing}
of $m$ is a point $\sigma(m,b)$, where $b$ differs from $\Pi(m)$ only
in the smoothing parameters, and those of $b$ are real and positive. We
write it $\sigma(m,t)$, with $t$ the smoothing parameters of $b$. It is
a very free map $\Pone\to X$ with the same values at the markings as
$m$. A continuous family of such points of $\ccN$ is a continuous family
of maps $\Pone\to X$ (\cref{pre:convergence}).

\begin{corollary}\label{stab:cor}
Let $M$ be a compact space and $k\mapsto m_k$ a continuous map from $M$
to $\ccN$, over points of $T$ with real nonnegative smoothing
parameters.
\begin{enumerate}
\item There is $\delta>0$ such that $\sigma(m_k,t)$ is defined and
continuous in $(k,t)$, for all positive real $t$ within $\delta$ of the
smoothing parameters of $m_k$ in the maximum norm.
\item Two smoothings $\sigma(m_k,t)$ and $\sigma(m_k,t')$ as in (i),
with $t$ and $t'$ depending continuously on $k$, are homotopic through
small smoothings of the $m_k$.
\item Let $k\mapsto m'_k$ and $k\mapsto m''_k$ be continuous maps from
$M$ to $\ccN$ with $\Pi(m'_k)=\Pi(m''_k)$ for all $k$. If both are
uniformly close enough to $k\mapsto m_k$, then they are homotopic
through continuous maps $M\to\ccN$ with the same composition with
$\Pi$.
\end{enumerate}
\end{corollary}

\begin{proof}
Assertion (i) follows from \cref{stab:choices}(i) by compactness. For
(ii), let the parameters run along the segment from $t$ to $t'$. For
(iii), use the paths of \cref{stab:choices}(ii), which are defined by
compactness.
\end{proof}

\sssec{}\label{stab:choices-uses}\label{stab:choices-indep}
We will use \cref{stab:cor} in three ways.

\begin{enumerate}[label=\textup{(\alph*)}]
\item A homotopy of such maps, parametrized by a compact space, can be
smoothed as a whole.
For instance, one may replace each smoothing
parameter $t_i$ by $\max(t_i,\tau)$ for a small $\tau>0$. This is
\cref{stab:cor}(i).
\item For a fixed compact family, sufficiently small smoothings are
independent of the choices up to homotopy, by \cref{stab:cor}(ii) and (iii).
\item Let $k\mapsto m'_k$ be a continuous map from $M$ to $\ccN$ such
that $\Pi(m'_k)$ differs from $\Pi(m_k)$ only in the smoothing
parameters, which are real and positive. If it is uniformly close
enough to $k\mapsto m_k$, then it is homotopic to a small smoothing of
the $m_k$ with the same parameters, by \cref{stab:cor}(i) and (iii).
\end{enumerate}

\section{The stabilizing sphere}\label{sec:stab}

We first exhibit a component $\ccM$ of the space of very free curves whose
general fibre under evaluation at $0$ is irreducible
(\cref{stab:family}). We also fix the point $x$ and the stabilizing sphere
$\gamma$ (\cref{stab:x-ssec}). 

We then define $\Shol$ and compare it
with $\Stop$ (\cref{stab:S}), and show that attaching neutral bubbles
near $0$ gives iterates of $\Shol$ (\cref{stab:iterate}).

\ssec{A family of very free curves}\label{stab:family-ssec}
We will graft rational curves at points whose images in $X$ vary.
\Cref{stab:family} provides a component of very free curves in which a
curve through $y$ can be followed continuously as $y$ moves along an
arc in $X$ (\cref{disks:arcs-apply}).

\sssec{}\label{stab:V}
Let $\Mor(\Pone,X)^{\mathrm{vf}}\subset\Mor(\Pone,X)$ be the open subscheme of very free maps.

By \cref{pre:criterion}, applied to the constant family $\Pone$ with
$\Sigma$ the point $0$ or the two points $0$ and $\infty$, the scheme
$\Mor(\Pone,X)^{\mathrm{vf}}$ is smooth, and so are the evaluation maps
$\ev_0\colon\Mor(\Pone,X)^{\mathrm{vf}}\to X$ and $(\ev_0,\ev_\infty)\colon\Mor(\Pone,X)^{\mathrm{vf}}\to X\times X$.
In particular the irreducible components of $\Mor(\Pone,X)^{\mathrm{vf}}$ are pairwise
disjoint.

\begin{lemma}\label{stab:family}
Some irreducible component $\ccM$ of $\Mor(\Pone,X)^{\mathrm{vf}}$ maps onto $X$ by $\ev_0$,
and the fibres of $\ev_0\colon\ccM\to X$ over a dense Zariski open
subset $U\subset X$ are irreducible.
\end{lemma}

\begin{proof}
This is essentially due to Koll\'ar
\cite[Theorem~3]{KolPi}, \cite[Remark~7]{KolLef}. We use the refinement
of Tian and Xu \cite[Proposition~3.2]{TX}. Exchanging $0$ and $\infty$,
they give, for fixed $a\in X$, a component $W$ of $\ev_\infty^{-1}(a)$
in $\Mor(\Pone,X)^{\mathrm{vf}}$ mapping onto $X$ by $\ev_0$ with
geometrically integral generic fibre.

Let $\ccM$ be the component of $\Mor(\Pone,X)^{\mathrm{vf}}$ containing
$W$. The components of the geometric generic fibre of
$\ev_0\colon\ccM\to X$ are disjoint, since $\ev_0$ is smooth, and
conjugate, since $\ccM$ is irreducible. The one containing the
geometric generic fibre of $W$ is Galois invariant, hence unique. The
assertion follows by spreading out.
\end{proof}

\ssec{The point and the stabilizing sphere}\label{stab:x-ssec}

\sssec{}\label{stab:x}
We fix $x$ as in \cref{intro:x}. Every map through $x$ is free, and
$x\in U$ for the open set of \cref{stab:family}.

\sssec{}\label{stab:curves}
Let $h\in\ccM$ with $h(0)=x$. Since $\ev_0\colon\ccM\to X$ is a
submersion, it has a holomorphic section $y\mapsto h_y$ on a
neighbourhood of $x$, with $h_x=h$. We set
\begin{equation}\label{stab:eq-curves}
\begin{gathered}
\eta_y(w)
:=
h_y(w^2),
\\
\gamma(u)
:=
h\left(\frac{u}{(u-1)^2}\right).
\end{gathered}
\end{equation}
Both spheres are very free of class $2[h]$. We have
$\gamma(0)=\gamma(\infty)=x$ and $\eta_y'(0)=0$; we call such a sphere
\emph{neutral}.

\ssec{Stabilization}\label{stab:S}
We define the stabilization $\Shol$ by gluing $\gamma$ before $f$ and
smoothing, and compare it with $\Stop$.

\sssec{}\label{stab:S-family}
Consider the family $z=\varepsilon u$ inside 
$\Pone_z\times\Pone_u\times\bbA^1_\varepsilon$. This is the blow-up of
$\Pone_z\times\bbA^1_\varepsilon$ at $(0,0)$. At $\varepsilon=0$ the
exceptional sphere, with coordinate $u$, meets the original sphere at
$u=\infty$, $z=0$. The sections $z=u=0$ and $z=u=\infty$ give the
markings of \cref{stab:setting}, with smoothing parameter $\varepsilon$.

\sssec{}\label{stab:S-unobs}
For $f\in\Hol_x$, we put $\gamma$ on the exceptional sphere and $f$
on the original one. The resulting map $(\gamma,f)$ is unobstructed
relative to the markings by \cref{pre:trees}, since $f$ is free and
$\gamma$ is very free. Thus its small smoothings are very free by \cref{stab:smoothing}. Compare
\cite[Application~17]{AK} and \cite[proof of Proposition~9.37(b)]{Debarre}.

\sssec{}\label{stab:S-def}
By \cref{pre:convergence} the map $(\gamma,f)$ varies continuously
with $f$. We choose a continuous function $\varepsilon(f)>0$ so small
that $\sigma((\gamma,f),\varepsilon)$ is defined for
$0<\varepsilon\le\varepsilon(f)$
and put
$$
\Shol(f)
:=
\sigma((\gamma,f),\varepsilon(f))
\in
\Hol_x^{\mathrm{vf}}.
$$
This defines a continuous map over $X$, that is, preserving the value
at $\infty$. By \cref{stab:choices}(ii), after decreasing two choices of
$\varepsilon(f)$ to a common smaller continuous positive function,
$\Shol$ is well defined up to homotopy over $X$.

\begin{lemma}\label{stab:comparison}
Viewed as maps to $\Top_x$, the stabilization $\Shol$ and the
restriction $\Stop|_{\Hol_x}$ are homotopic through maps preserving
the value at $\infty$. In particular, $\Shol$ adds $[\gamma]$ to the
class of a sphere.
\end{lemma}

\begin{proof}
For $\varepsilon\ge0$ we parametrize the fibre of $z=\varepsilon u$
by sending $re^{i\vartheta}$ to the point with
$$
|z|+\frac{|u|}{1+|u|}
=
r
\qquad\text{and}\qquad
\arg z
=
\arg u
=
\vartheta,
$$
ignoring arguments at $0,\infty$. For $\varepsilon>0$ strict
monotonicity in $|z|$ gives a radial homeomorphism in the
$z$-coordinate. At $\varepsilon=0$ the unit circle collapses to the
node, and composition with $(\gamma,f)$ gives exactly $\Stop(f)$ of
\cref{intro:T}. Continuity in $\varepsilon$ follows by compactness and
uniqueness of the point with given $r$ and $\vartheta$.

We then run $\varepsilon$ from $0$ to $\varepsilon(f)$, composing with
the corresponding small smoothings of $(\gamma,f)$, and undo the radial
reparametrization by linear interpolation of radii. The composite maps
are continuous also at $\varepsilon=0$, since the universal evaluation
is continuous on the universal curve, nodes included. 

This gives a homotopy from $\Stop|_{\Hol_x}$ to $\Shol$ in $\Top_x$ preserving the
value at $\infty$.
\end{proof}

\ssec{Another description of the iterated stabilization}\label{stab:bubbles-ssec}
We give another description of $\Shol^N$, up to homotopy. Instead of
attaching $N$ copies of $\gamma$ successively, we attach $N$ neutral
bubbles to $f$ and smooth all the nodes at once.

\sssec{}\label{stab:bubbled}

Fix a compact $K\subset\Hol_x^{\mathrm{vf}}$ and distinct
$c_1,\ldots,c_N$ in a punctured disc about $0$, so small that
$h_{f(c)}$ is defined throughout it for $f\in K$. We blow up
$\Pone\times\bbA^N$ along $z=c_i$, $t_i=0$ for each $i$, keeping the
markings at $0,\infty$. This is a family as in \cref{stab:setting},
and its fibre over the origin consists of $\Pone$ (the main sphere)
with a copy of $\Pone$ (the $i$-th bubble) attached by $0$ at each
$c_i$.

Over the origin, we put $f$ on the main sphere and $\eta_{f(c_i)}$ on
the $i$-th bubble, with coordinate $w_i=t_i/(z-c_i)$. The resulting
maps $\hat f$ vary continuously by \cref{pre:convergence} and are
unobstructed relative to the markings by \cref{pre:trees}. For small
$t=(t_1,\ldots,t_N)$ with $t_i>0$, the same for all $f\in K$, the
smoothings $\sigma(\hat f,t)$ are defined by \cref{stab:cor}(i). We call
$f\mapsto\sigma(\hat f,t)$ a \emph{simultaneous smoothing} of $\hat f$.

\begin{lemma}\label{stab:iterate}
On $K$, the map $\Shol^N$ is homotopic to every sufficiently small
simultaneous smoothing of $\hat f$, through very free maps with the
same values at $0$ and $\infty$.
\end{lemma}

\begin{proof}
We argue by induction on $N$, the case $N=0$ being clear. 

All the
homotopies below are through very free maps with the same values at $0$
and $\infty$, and depend continuously on $f\in K$.

We may assume that the points $c_i$ lie on the positive real axis with
$0<c_N<\cdots<c_1$, since the configuration space of $N$ distinct
points in the punctured disc is path-connected. Indeed, we can let
the $c_i$ vary as additional base parameters in \cref{stab:bubbled}.
Apply \cref{stab:choices-uses}(a) over $K$ times a path of configurations
and compare the smoothings at its ends by \cref{stab:choices-uses}(b),(c).

\sssec*{Step 0. The ambient family}
Write the blow-ups of \cref{stab:bubbled} as $(z-c_i)w_i=t_i$. Keep the
first $N-1$ equations and replace the last by
$$
z
=
\varepsilon u,
$$
$$
(u-1)w
=
\mu,
$$
in a product of projective lines, over the parameters with
$\varepsilon\ne c_i$ for $i<N$, so that the bubbles are attached at
distinct points. With the markings $u=0$ and $z=\infty$
of \cref{stab:S-family}, this is a family as in \cref{stab:setting},
with smoothing parameters $t_i$ for $i<N$, $\varepsilon$ and $\mu$.
Indeed, near a
node all the equations but one express a coordinate in terms of the
others, and the remaining one has the form $xy=t$ (with $y=1/u$ at
$u=\infty$). Elsewhere the family is smooth. For $\varepsilon\ne0$ the
new equations give $(z-\varepsilon)w=\varepsilon\mu$. So at
$\varepsilon=c_N$ we recover the family of \cref{stab:bubbled}, with
$t_N=c_N\mu$.

\begin{figure}[htbp]
\centering
\begin{tikzpicture}[x=1cm,y=1cm,every node/.style={font=\footnotesize}]
  % Left: gamma glued before f.
  \begin{scope}[shift={(1.7,0)}]
    \draw[line width=0.8pt] (-0.68,0) circle (0.68);
    \draw[line width=0.8pt] (0.68,0) circle (0.68);
    \fill (0,0) circle (1.6pt);
    \fill (-1.36,0) circle (1.5pt) node[left] {$0$};
    \fill (1.36,0) circle (1.5pt) node[right] {$\infty$};
    \node at (-0.68,0) {$\gamma$};
    \node at (0.68,0) {$f$};
    \node[align=center] at (0,-1.25) {$\mu=1$};
  \end{scope}
  \draw[->,line width=0.75pt] (3.75,0) -- (4.75,0)
    node[midway,above,font=\scriptsize] {$\mu\to0$};
  % Middle: the central map.
  \begin{scope}[shift={(7.0,0)}]
    \draw[dashed,line width=0.75pt] (-0.64,0) circle (0.64);
    \draw[line width=0.8pt] (0.64,0) circle (0.64);
    \draw[line width=0.8pt] (-0.64,1.14) circle (0.50);
    \fill (0,0) circle (1.6pt);
    \fill (-0.64,0.64) circle (1.6pt);
    \fill (-1.28,0) circle (1.5pt) node[left] {$0$};
    \fill (1.28,0) circle (1.5pt) node[right] {$\infty$};
    \node at (-0.64,0) {$x$};
    \node at (0.64,0) {$f$};
    \node at (-0.64,1.14) {$\eta_x$};
    \node[anchor=west,font=\scriptsize] at (-0.27,0.83) {$u=1$};
    \node[align=center] at (0,-1.25) {central map};
  \end{scope}
  \draw[<-,line width=0.75pt] (9.25,0) -- (10.25,0)
    node[midway,above,font=\scriptsize] {$\varepsilon\to0$};
  % Right: f with the bubble at epsilon.
  \begin{scope}[shift={(12.1,0)}]
    \draw[line width=0.8pt] (0,0) circle (0.74);
    \coordinate (att) at (132:0.74);
    \coordinate (tc) at (132:1.24);
    \draw[line width=0.8pt] (tc) circle (0.50);
    \fill (att) circle (1.6pt);
    \fill (-0.74,0) circle (1.5pt) node[left] {$0$};
    \fill (0.74,0) circle (1.5pt) node[right] {$\infty$};
    \node at (0.04,-0.02) {$f$};
    \node at (tc) {$\eta_{f(\varepsilon)}$};
    \node[anchor=west,font=\scriptsize] at (-0.18,0.84) {$z=\varepsilon$};
    \node[align=center] at (0,-1.25) {$\varepsilon>0$};
  \end{scope}
\end{tikzpicture}
\caption{Both $\gamma$ glued before $f$ (left, as $\mu\to0$) and $f$
with $\eta_{f(\varepsilon)}$ attached at $z=\varepsilon$ (right, as
$\varepsilon\to0$) degenerate to the same nodal map (middle, with the
dashed component mapped to $x$).}
\label{fig:degeneration}
\end{figure}
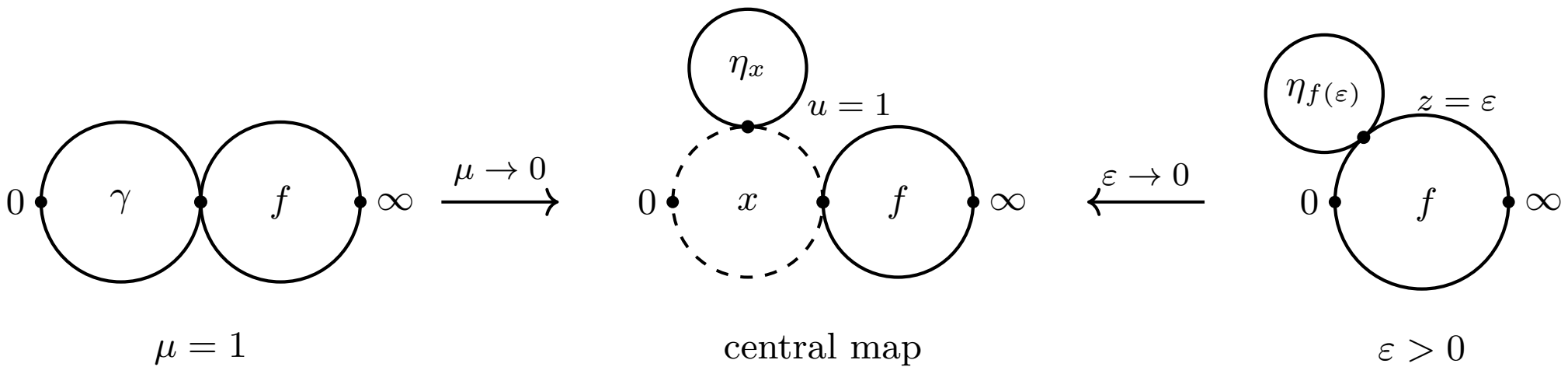

\sssec*{Step 1. Moving the last bubble}
Keep $t_i=0$ for $i<N$. We follow \cref{fig:degeneration} from right to
left, leaving $f$ and the first $N-1$ bubbles unchanged. With $\mu=0$,
decrease $\varepsilon$ from $c_N$ to $0$, with $\eta_{f(\varepsilon)}$
on the bubble attached at $\varepsilon$. On the way $\varepsilon$ does
not meet the other $c_i$. At $\varepsilon=0$ the
\emph{middle component} $z=0$ appears, with coordinate $u$: it is the
exceptional sphere of \cref{stab:S-family}. It carries
the marking $u=0$ and is mapped to $x$. The last bubble is now attached
to it at $u=1$ and carries $\eta_x$.

Then keep $\varepsilon=0$ and increase $\mu$ from $0$ to $1$. For
$\mu>0$ the middle component and the last bubble form one sphere, on
which both $u$ and $w=\mu/(u-1)$ are coordinates. This sphere meets the
main sphere at $u=\infty$, that is, at $w=0$, and its marking $u=0$ is
the point $w=-\mu$. Both points have to be sent to $x=h(0)$, and for
$\mu=0$ the map has to be $\eta_x(w)=h(w^2)$ on the last bubble. The
polynomial $w(w+\mu)$ vanishes at both points and is $w^2$ for $\mu=0$.
So on the middle component and the last bubble we use
$$
h(w(w+\mu))
=
h(uw^2)
=
h\left(\frac{\mu^2u}{(u-1)^2}\right),
$$
the last equality holding for $\mu>0$. The two paths meet continuously.
Indeed, $f(\varepsilon u)$ tends to $x$ on the middle component, while
$w(w+\mu)$ tends to $0$ for fixed $u\ne1$ and to $w^2$ for fixed $w$. The
degree is constant along the path, so \cref{pre:convergence} applies,
also to sequences in which $f$ varies in $K$. At $\mu=1$ the argument
of $h$ is $u/(u-1)^2$, so we have $\gamma$ on the middle component,
glued before $f$ with its first $N-1$ bubbles. This is the reason for
the formula defining $\gamma$ in \eqref{stab:eq-curves}.

\sssec*{Step 2. Smoothing the other bubbles}
Keep $(\varepsilon,\mu)=(0,1)$ and $\gamma$ fixed. Increase the $t_i$
with $i<N$ together from $0$ to small positive values $t'$, smoothing
$f$ with its first $N-1$ bubbles in the family of \cref{stab:bubbled}
for these bubbles. Let $f'$ be the resulting sphere. For $N=1$ put
$f'=f$. This extends our path to the map $(\gamma,f')$ of
\cref{stab:S-unobs}, by \cref{pre:convergence}.

All these maps are unobstructed relative to the markings, by
\cref{pre:trees}. Indeed, the main sphere carries the marking
$z=\infty$, so it belongs to the chain joining the markings, and the
map on it is very free: it is $f$ or one of its smoothings
(\cref{stab:smoothing}). The map on the middle component is
constant or very free, and the bubbles are free.

\sssec*{Step 3. Smoothing the path}
We smooth the whole path as in \cref{stab:choices-uses}, replacing
each smoothing parameter $t$ by $\max(t,\tau)$ for a common small
$\tau>0$. We take $\tau$ below $c_N$, to stay in $T$, and below the
components of $t'$.

By \cref{stab:choices-uses} we may compare the ends of the smoothed
path with smoothings made in restrictions of the family. At the start
$\varepsilon=c_N$ is fixed. The restriction to $\varepsilon=c_N$ is the
family of \cref{stab:bubbled}, so we get a simultaneous smoothing of
$\hat f$, with $t_N=c_N\tau$. At the end only $\varepsilon$ varies.
With $\mu=1$ and the $t_i$ fixed and positive, $w$ and the $w_i$ are
functions of $z$ and $u$, and the restriction is the family of
\cref{stab:S-family}. So we get a small smoothing of $(\gamma,f')$ in
that family, which is homotopic to $\Shol(f')$ (\cref{stab:S-def}).

By induction $f'$ is homotopic to $\Shol^{N-1}f$, for $t'$ small. Since
$\Shol$ is continuous, $\Shol(f')$ is homotopic to $\Shol^Nf$.
Simultaneous smoothings of $\hat f$ with different small parameters are
homotopic (\cref{stab:choices-uses}), which concludes the proof.
\end{proof}

\section{Relative holomorphic replacement}\label{sec:rep}

Here we prove \cref{rep:main}, assuming the approximation lemma, which
is deferred to \cref{sec:analytic}. We then deduce the main theorem and its
corollaries.

\ssec{Three reductions}\label{rep:reductions}

We are given a map of pairs
$$
s
\colon
(P,A)
\longrightarrow
(\Top_x,\Hol_x).
$$
We want $N\ge0$ and a family $f\colon P\to\Hol_x$ homotopic to $\Stop^N s$ on $P$
and whose restriction to $A$ is homotopic to $\Shol^N(s|_A)$ through
holomorphic spheres. All homotopies preserve the values at $0$ and
$\infty$.

We first reduce to the case where $s_p$ is holomorphic and very free on
a collar of $A$, and real analytic for every $p$.

\sssec{}\label{rep:veryfree}
First, we may assume that $s_p$ is very free for every $p\in A$.
Indeed, by \cref{stab:comparison} we have a homotopy on $A$ from
$\Stop\circ s|_A$ to $\Shol\circ s|_A$. Since
$$
(A\times\Pone)\cup(P\times\{0,\infty\})
\hookrightarrow
P\times\Pone
$$
is a cofibration, this homotopy extends to $P$ keeping the values at
$0$ and $\infty$, yielding a family $s'\simeq\Stop\circ s$ with
$s'|_A=\Shol\circ s|_A$ landing in $\Hol_x^{\mathrm{vf}}$
(\cref{stab:S-def}). Proving \cref{rep:main} for $s'$ with $N$
stabilizations then proves it for $s$ with $N+1$.

\sssec{}\label{rep:regular}
We extend very freeness to a collar of $A$. In collar coordinates
$(a,\tau)$ we would like to replace $s_{(a,\tau)}$ by $s_a$, but
their values at $\infty$ may be different. So we lift the short geodesic from
$s_a(\infty)$ to $s_{(a,\tau)}(\infty)$ through the submersion
$\ev_\infty\colon\Hol_x^{\mathrm{vf}}\to X$, starting at $s_a$
(as in \cref{stab:choices}). The endpoint of the lift is uniformly
close to $s_{(a,\tau)}$ for $\tau$ small, and we interpolate between
the two by small geodesics in $X$, using a cutoff in $\tau$ so that $s$
is unchanged outside the collar and agrees with the lift on a smaller
collar.

\sssec{}\label{rep:analytic}\label{rep:analytic-collar}

Finally, we embed $X$ real analytically in a Euclidean space, with a
real analytic tubular retraction. By Stone--Weierstrass, we
approximate $s_p$ uniformly on $P\times\Pone$ by polynomials in the coordinates of
the round sphere $\Pone\subset\bbR^3$, with coefficients continuous in
$p$. We correct the
errors at $0$ and $\infty$ by adding an affine function of the height
on the round sphere. We keep $s_p$ on
a smaller collar, interpolating by a cutoff in $p$ inside the
holomorphic collar, and then retract to $X$. The resulting spheres are real
analytic and vary continuously in the smooth topology, by the Cauchy
estimates on the collar of \cref{rep:regular}. The straight homotopy
from $s_p$ to its approximation, followed by the retraction, and the
homotopy of \cref{rep:regular} are relative to $A$ and fix the values
at $0$ and $\infty$.

\ssec{Choosing the rational curves}\label{disks:cover-ssec}

In \cref{disks:motion}, each disc will slide out from near $0$ to its
final square along a slightly perturbed meridian $\rho'$, carrying a
curve $g\in\ccM$ with $g(0)=s_p(c)$ that starts as $h_{s_p(c)}$ near
$0$. In this subsection we produce a finite open cover $(V_j)$ of $P$
and continuous lifts of $s_p\circ\rho'$ into $\ccM$ for $p\in\overline V_j$
and $\rho'$ close to a meridian.

\sssec{}\label{stab:arcs}
We can easily lift short pieces of a path in $X$ using local sections
of the submersion $\ev_0\colon\ccM\to X$. To glue two consecutive local
sections at a point $y\in U$, we use the irreducibility of the fibre
$\ccM_y$ (\cref{stab:family}): any two continuous local sections of
$\ev_0\colon\ccM\to X$ near $y\in U$ are homotopic through sections,
after shrinking about $y$.

Indeed, join the two values at $y$ by a path in the smooth irreducible
fibre. By \cref{stab:choices}(i) applied along this compact path, we can
move the path to nearby fibres. We then join its endpoints to the given
sections by \cref{stab:choices}(ii).

\sssec{}\label{disks:arcs-apply}
Fix $p$ and a \emph{meridian}, that is, a radial arc
$\rho\colon[0,1]\to\Pone$ from $0$ to $\infty$, parametrized at
constant speed. The arc $s_p\circ\rho$ starts at
$x\in U$ and is real analytic, hence it meets $X\setminus U$ only
finitely often.

We cover the interval $[0,1]$ by successive subintervals, on each of
which the arc can be lifted by a local section, starting with
$y\mapsto h_y$. In each overlap we choose a time at which the arc lies
in $U$, and we pass from one section to the next by the homotopy of
\cref{stab:arcs} on a short interval about that time, evaluating the
sections at the moving point of the arc. These short intervals are
taken disjoint. Compare
\cite[Lemma~4.1]{HW2}, where loops are lifted in this way.

\sssec{}\label{disks:Vj}
The same sections, homotopies and intervals work for all sufficiently
close paths. Thus the lift varies continuously with the path. We call
such a continuous assignment of lifts, on an open set of paths starting
at $x$, a \emph{lifting rule}.
By shrinking the neighbourhoods in $X$ to relatively compact ones
inside the domains of the sections and homotopies, we keep the lifts
in a compact subset of $\ccM$.

By compactness of $P$ and of the circle of meridians we need only
finitely many lifting rules. Thus we can fix a common compact subset of $\ccM$ and a common initial interval on which the lift is
$h_y$ at the point $y$ of the arc. By uniform continuity and the Lebesgue number lemma we
can also fix a finite open cover $(V_j)_{1\le j\le J}$ of $P$ and
$\epsilon>0$ with the following property. For each $j$ and each
meridian $\rho$, one rule works for $s_p\circ\rho'$ for all
$p\in\overline V_j$ and all paths $\rho'$ starting at $0$ and uniformly
within $\epsilon$ of $\rho$.

\ssec{Moving the discs}\label{disks:motion}

Two curves chosen over different $V_j$ need not agree on the overlap.
We give each its own disc in each square of the grid and use a
partition of unity on the weights. Where a curve ceases to be defined,
its disc will already be back near $0$, with the prescribed curve $h_y$.

\sssec{}\label{disks:cover}
Let $\varphi_0,\ldots,\varphi_J$ be a partition of unity subordinate to
the smaller collar retained in \cref{rep:analytic} and to the open sets
$V_j\setminus A$, and put $m=1-\varphi_0$, with $\varphi_0=0$ if $A$ is
empty.
Thus $m$ vanishes on $A$ and $s_p$ is very free near
$\overline{\{m\ne1\}}$. In particular $m(p)\dbar s_p=\dbar s_p$.

For $j\ge1$ we also choose a continuous function $0\le\theta_j\le1$
supported in $V_j\setminus A$ and equal to one on the support of
$\varphi_j$. We use $\theta_j$ to move the discs into place before
they acquire positive weight.

\sssec{}\label{disks:grid}
We use the two unit discs with coordinates $z$ and $1/z$ on $\Pone$.
In each of them we take the closed squares $K$ of a grid of side $\ell$
that are contained in the punctured open disc. The omitted area tends
to zero as $\ell\to0$. We use
the round area $\dd\nu=\dd^2z/(1+|z|^2)^2$, with $\dd^2z$ Euclidean
area, and measure radii about $c$ in the rotated coordinate
$$
\zeta_c(z)
=
\frac{z-c}{1+\bar c z}.
$$
In each square $K$ we place $J$ discs with centres $c_{K,j}$ and common
radius $\bar R_K=\kappa\sqrt{\nu(K)}$. For $\kappa>0$ small, independently
of $\ell$, we can fit the discs of twice these radii disjointly inside $K$, since
the round and Euclidean metrics are uniformly comparable on each unit
disc. We choose all the centres with distinct arguments in the $z$
coordinate. These are the \emph{final discs}, and we give them the
weights $\lambda_{K,j}=\varphi_j(p)/(\pi\kappa^2)$, so that
$$
\pi\sum_j\bar R_K^2\lambda_{K,j}
=
m(p)\nu(K).
$$

\sssec{}\label{disks:paths}
We join $0$ to each centre by the arc of its meridian that ends at the
centre. These arcs meet only at $0$, since the centres have distinct
arguments. We want each arc to miss all the other final discs. To
achieve this, we shrink the discs about their centres by a homeomorphism supported in
the discs of twice their radii, until each arc misses all the other
shrunken discs. We then apply the inverse homeomorphism to the
meridians and truncate them at the centres. The truncated arcs still meet only at $0$, and the meridians
have moved by $O(\ell)$.
Thus for $\ell$ small we can use \cref{disks:Vj} for the moved meridian
of each pair $(K,j)$, with a single lifting rule for
$p\in\overline V_j$. We keep its lift along the truncated arc.

\sssec{}\label{disks:start}\label{disks:coefficient}
Each disc starts at the point $c^0_{K,j}$ of its arc on a small circle
$|z|=\delta$ about $0$. We choose $\delta$ after fixing the grid, so small
that the arcs are still radial there, the lifts are given by $h_y$ and
\cref{stab:iterate} applies to the spheres $s_p$ with $p\in A$ and to
the starting points. The paths from these starting
points to the centres are compact and pairwise disjoint.

We want the bubbles at the starting points to have the same plumbing
parameter $t>0$ in the family of \cref{stab:bubbled}. So we give all the discs the same initial radius $r$,
determined by
\begin{equation}\label{dec:radii}
r^2
=
\frac{t}{1+\delta^2}.
\end{equation}
Indeed, at each starting point $c^0$ the point at which the bubble of
\cref{intro:graft} is evaluated is
\begin{equation}\label{dec:translation}
\frac{r^2}{\zeta_{c^0}(z)}
=
\frac{t}{z-c^0}+r^2\,\overline{c^0}.
\end{equation}

\sssec{}\label{disks:move}
For $0<t\le t_\ell$ with $t_\ell$ sufficiently small, the discs of
radius $r$ can move independently along their paths without meeting
one another, the other final discs or the points $0$ and $\infty$. We also take $r<\min_K\bar R_K$.
As $\theta_j(p)$ runs from zero to $1/2$, the disc of $(K,j)$ moves
along its path at radius $r$, and as $\theta_j(p)$ runs from $1/2$ to
one, its radius increases to $\bar R_K$ at the final centre.

For $\theta_j(p)>0$, the curve of the disc of $(K,j)$ is the one given
at its current centre $c$ by the lifting rule of this pair. For
$\theta_j(p)=0$ it is $h_{s_p(c^0_{K,j})}$, as prescribed by every rule at the starting point.
This last formula makes sense on all of $P$ for $\delta$ small, since
$s_p(0)=x$. Thus the curves are defined continuously on $P$ and remain in a fixed
compact set, enlarging that of \cref{disks:Vj} by the $h_y$ for $y$ in
a small closed ball about $x$.
Over $A$ every disc stays at its starting point and has weight zero.

\ssec{The approximation lemma}\label{rep:approx-ssec}

We state the only result we need from \cref{sec:analytic}.

\sssec{}\label{rep:data}
Let $\ell=\ell_n$ tend to zero and set $t_n=t_{\ell_n}$. Number the
pairs $(K,j)$ by $i=1,\ldots,N$ and denote the current discs, centres, radii,
weights and curves by $\Delta_i$, $c_i$, $R_i$, $\lambda_i$ and $g_i$.
They vary continuously on $P\times(0,t_n]$. Recall that the $s_p$
vary continuously in the smooth topology and are holomorphic and very
free near $\overline{\{m\ne1\}}$ (\cref{rep:analytic,disks:cover}).
The discs are disjoint and avoid $0$ and $\infty$. We have
$g_i(0)=s_p(c_i)$, with all $g_i$ in a fixed compact subset of $\ccM$,
and $0\le\lambda_i\le\Lambda=1/(\pi\kappa^2)$. Moreover, uniformly in
$(p,t)$,
\begin{equation}\label{rep:measure}
\begin{gathered}
\max_i R_i
\longrightarrow
0,
\\
\pi\sum_i R_i^2\lambda_i\,\delta_{c_i}
\longrightarrow
m(p)\nu.
\end{gathered}
\end{equation}
Indeed, every disc of positive weight is in its final position with
its final radius. Hence by \cref{disks:grid} the second convergence follows by
Riemann sums against any continuous function on $\Pone$.

\sssec{}\label{rep:parts}\label{rep:addition}\label{rep:Pin}
We specify the interpolation mentioned in \cref{intro:graft}. As in
\cite[\S4]{DGX}, take charts $\psi_y$ centred at $y$ with values in
$T_{X,y}$, holomorphic in the argument, smooth in $y$, with differential
the identity at $y$. They are obtained from the charts of a finite
holomorphic atlas, after a translation and a linear change of
coordinates, by averaging with a partition of unity in $y$.

\sssec{}\label{rep:pinch}

For a disc of centre $c$ and radius $R$, put $\zeta=\zeta_c(z)$ and
$\chi_R=\chi(|\zeta|/R)$, where $0\le\chi\le1$ is smooth, zero near
$[0,1/2]$ and one near $[1,\infty)$. Graft $G$ with $G(0)=s_p(c)$
by taking $G(R^2/\zeta)$ on the \emph{core} $|\zeta|\le R/2$ and
$$
(1-\chi_R)G(R^2/\zeta)+\chi_R s_p(z)
$$
on the annulus, in the chart $\psi_{s_p(c)}$. For our compact families
and $n$ large both values on the annulus lie in a common ball of this
chart. Off the discs keep $s_p$. For disjoint discs $\Delta_i$ and
spheres $G_i$ we write $\Graft(s_p;\Delta_i,G_i)$ for the result.

\sssec{}\label{rep:T}
Put $G_i^0(w)=g_i(w^2)$ and define $T\colon P\times(0,t_n]\to\Top_x$,
written $(p,t)\mapsto T_{p,t}$, by
$$
T_{p,t}
:=
\Graft(s_p;\Delta_i,G_i^0).
$$
Thus $T_{p,t}$ uses only neutral bubbles. The weights enter the proof
of the following lemma, where they prescribe the derivatives of the
bubbles as in \cref{intro:cancel}.

\begin{lemma}[Approximation]\label{lem:approximation}
For  sufficiently large $n$, there is a continuous family of
holomorphic spheres $F\colon P\times(0,t_n]\to\Hol_x$, written
$(p,t)\mapsto F_{p,t}$, such that:
\begin{enumerate}
\item the diagram
$$
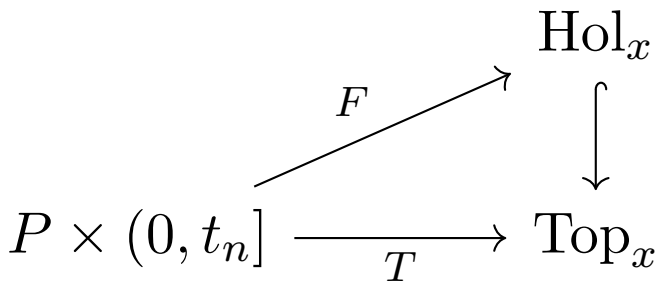
\begin{tikzcd}[column sep=large]
& \Hol_x \arrow[d, hook] \\
P\times(0,t_n] \arrow[r, "T"'] \arrow[ur, "F"] & \Top_x
\end{tikzcd}
$$
commutes up to a homotopy preserving the value at $\infty$;
\item for every $p\in A$ and $t\in(0,t_n]$,
\begin{equation}\label{rep:boundary}
\operatorname{dist}_{C^0}(F_{p,t},T_{p,t})
\le
C\Bigl(\sum_i R_i^2\Bigr)^{1/4},
\end{equation}
with a constant $C$ independent of $n$, $p$ and $t$.
\end{enumerate}
\end{lemma}

\ssec{Proof of relative holomorphic replacement}\label{rep:proof-ssec}\label{rep:home}

\begin{proof}[Proof of \cref{rep:main}]
Fix a sufficiently fine grid by \cref{lem:approximation}. This fixes
the number $N$ of bubbles. We will take $f(p)=F_{p,t}$ for a single
small $t>0$. We treat the two triangles of the statement separately.

\sssec*{Step 1. The lower triangle}
By the above lemma, we may replace $F_{p,t}$ by $T_{p,t}$. Multiplying all $\theta_j(p)$ by a factor decreasing from one to zero we bring
the discs back near $0$, with bubbles $\eta_{s_p(c_i^0)}$.

Now take a small disc $D$ around $0$ containing these discs and precompose
$s_p$ with a radial homotopy collapsing $D$ to $0$, letting the
bubbles follow the values at their centres. We can first shrink the
radii uniformly, keeping them positive, so that the interpolation
remains defined throughout. On $D$, we now have the constant map to $x$ with $N$ copies of $\eta_x$ grafted on the fixed discs, independently of $p$.
This map $D\to X$ sends the centre and the boundary of $D$ to $x$, and
has class $N[\gamma]$.
Indeed, each graft adds $[\eta_x]=[\gamma]$ by \eqref{stab:eq-curves},
since the omitted cap and the interpolating annulus lie in the same
contractible chart.

The same holds for the disc $|z|\le N$ of $\Stop^N s_p$ by
\cref{intro:T}.
The two disc maps are homotopic relative to the centre and boundary,
since $D/(\partial D\cup\{0\})\simeq\bbS^2\vee\bbS^1$ and $X$ is simply connected. One homotopy works for all $p$. Outside these discs
both maps are $s_p$ up to radial reparametrization. This proves the commutativity of the
lower triangle. In particular
\begin{equation}\label{rep:degree}
\deg F_{p,t}
=
\deg s_p+N\deg\gamma .
\end{equation}

\sssec*{Step 2. The upper triangle}
Over $A$, the discs were at their starting points all along.
Let $\hat s_p$ be the map of \cref{stab:bubbled} for the sphere $s_p$
and the points $c_i^0$: it is $s_p$ on the main sphere and
$\eta_{s_p(c_i^0)}$ on the bubble attached at $c_i^0$. We claim that
$F_{p,t}$ extends at $t=0$ by precisely this map in the relative scheme of maps
for the diagonal $t_1=\cdots=t_N=t$.

Indeed, \eqref{rep:boundary} bounds the distance from $F_{p,t}$ to
$T_{p,t}$ by $C(Nr^2)^{1/4}$, which tends to zero. Away from the
attaching points $T_{p,t}$ equals $s_p$ on compact sets for small $t$.
On the $i$-th bubble, with coordinate $w=t/(z-c_i^0)$, it equals
$$
\eta_{s_p(c_i^0)}(w+r^2\overline{c_i^0})
$$
on compact subsets of $w\ne0$, since these lie in the core for small
$t$ by \eqref{dec:translation}. This gives convergence away from the
nodes, also as $p$ varies in $A$. The degrees agree by
\eqref{rep:degree}, so \cref{pre:convergence} proves the claim.

The map $\hat s_p$ is unobstructed relative to the markings
(\cref{stab:bubbled}). By
\cref{stab:choices-uses} and compactness of $A$, for all sufficiently
small $t>0$ the family $F_{p,t}|_A$ is homotopic to a small smoothing
with the same parameters and the same values at $0$ and $\infty$. By \cref{stab:iterate}
this smoothing is homotopic to $\Shol^N(s|_A)$. Both homotopies are
through holomorphic spheres.
\end{proof}

\ssec{Proofs of the main theorem and its corollaries}\label{rep:deduce}

We treat the two maps of \cref{thm:honest} together, since all our
homotopies preserve the value at $\infty$.

\sssec{}\label{rep:Stop-equiv}
Reading a sphere along the circles $|z|=r$ gives a path in the free
loop space $LX$ between two constant loops. The operation $\Stop$
glues the path of $\gamma$ before the path of the sphere. Gluing the
reverse path instead is a
homotopy inverse, also for prescribed endpoint. This proves the
assertion of \cref{intro:comparison-maps}.

\sssec{}\label{rep:compact-classes}
Every map from $\bbS^k$ to a sequential homotopy colimit factors up to
homotopy through one term \cite[Tag~067U]{Kerodon}. Indeed, in the
mapping telescope its image has bounded height by compactness, and
a finite telescope retracts onto its last term.

\begin{proof}[Proof of \cref{thm:honest}]
We write $\Hol^+\to\Top^+$ for either of the two maps of
\cref{thm:honest}, and call \emph{terms} the spaces of the two
sequences. Let $k\ge0$. Every map from $\bbS^k$ to $\Top^+$ is
freely homotopic to one coming from $\Hol^+$.
Indeed, represent it in one term and apply the lower triangle of
\cref{rep:main} with $P=\bbS^k$ and $A=\varnothing$. The resulting
holomorphic family represents the required map $N$ terms further on in the sequence.

Conversely, suppose a sphere in $\Hol^+$ bounds a ball in $\Top^+$. By \cref{rep:compact-classes}, we can represent the sphere by a map to one term of the sequence. Its image already bounds in the
corresponding term of $\Top^+$, since the inclusion of this term in
$\Top^+$ is a weak homotopy equivalence by \cref{rep:Stop-equiv}.
We now apply the upper
triangle of \cref{rep:main} with $(P,A)=(\bbD^{k+1},\bbS^k)$.
After $N$ further stabilizations, we have a holomorphic filling up to
a holomorphic homotopy on the boundary. Adjoining this homotopy yields a filling in $\Hol^+$.

For $k=0$, this gives the bijection on components. For $k\ge1$ the
second argument gives injectivity on $\pi_k$, since a freely null-homotopic
sphere is also based null-homotopic. 
For surjectivity, we move the base point of the lift obtained in the first argument to the prescribed one along a path in its component. The ambiguity is the action of $\pi_1$ of the target on $\pi_k$, which
is trivial. Indeed, by \cref{rep:Stop-equiv} the targets are weakly
equivalent to $\Top_x=\Omega^2X$ and $\Top_{x,y}\simeq\Omega LX$,
respectively. For the latter, append a path of constant loops from
$y$ to $x$. Each component of a loop space is simple, by translation
to the identity component.
\end{proof}

\begin{proof}[Proof of \cref{intro:quasifibration}]
The maps $\Hol_x^+\to\Top_x^+\leftarrow\Top_x$ are over $X$, using
the homotopies of \cref{stab:comparison} on the cylinders. On the first
half of each cylinder of $\Hol_x^+$ the first map follows the cylinder
of $\Top_x^+$, and on the second half it follows the homotopy between
$\Stop$ and $\Shol$ of \cref{stab:comparison}, in the next term.
Their restrictions to the fibres at $y$ are
$\Hol_{x,y}^+\to\Top_{x,y}^+\leftarrow\Top_{x,y}$. Indeed, the
preimage of $y$ in the disjoint union of the cylinders is closed
and saturated, so the quotient restricts to a quotient on it.
Thus we have weak equivalences both on total spaces and on fibres.
Since $\Top_x\to X$ is a fibration, the fibre of $\Hol_x^+\to X$
maps by a weak equivalence to its homotopy fibre, as wanted.
\end{proof}

\begin{proof}[Proof of \cref{intro:classes}]
By simple connectedness and the Hurewicz theorem, we can represent $\beta$ by a continuous
sphere based at $x$. We may prescribe its value $y$ at $\infty$ by
homotopy extension. We now apply \cref{rep:main} with $P$ a point: this gives an element of $\Hol_{x,y}$ of class $\beta+N[\gamma]$.
Each further stabilization is very free by \cref{stab:S-def}, with the
same value at $\infty$. So for each $y$ there is a very free sphere in
$\Hol_{x,y}$ of class $\beta+j[\gamma]$ for all large $j$.

The bound on $j$ can be taken independent of $y$. Indeed, let
$X_j\subset X$ be the set of the values at $\infty$ of the very free
spheres in $\Hol_x$ of class $\beta+j[\gamma]$. It is open, since
$\ev_\infty\colon\Hol_x^{\mathrm{vf}}\to X$ is a submersion
(\cref{stab:V}). Applying $\Shol$ shows that $X_j\subset X_{j+1}$, and
the $X_j$ cover $X$. Since $X$ is compact, $X_j=X$ for all large $j$.

In particular, for large $j$ both $\beta+j[\gamma]$ and $j[\gamma]$ are
classes of holomorphic maps from $\Pone$, hence multiples of classes of
rational curves. It remains to take their difference.
\end{proof}

\section{Proof of the approximation lemma}\label{sec:analytic}

We prove \cref{lem:approximation}. We will use the freedom to prescribe
the first jets of the bubbles both to cancel $\dbar s_p$ and to account
for the cokernel of the $\dbar$-operator on $s_p^*T_X$.

\ssec{Outline of the proof}\label{solve:outline}

\sssec{}
We put $E=s_p^*T_X$ and let $D$ be the $(0,1)$-part of its
connection. A small section $v$ of $E$ displaces $s_p$ to a sphere
$\Phi(\cdot,v)$, which is holomorphic if and only if
$$
Dv+\alpha_\Phi(\cdot,v)
=
0.
$$
Here $\alpha_\Phi(z,q)$ is an $E$-valued $(0,1)$-form, holomorphic in $q$,
with $\alpha_\Phi(\cdot,0)=\dbar s_p$ (\cref{rep:equation}). This
equation has two defects: $D$ need not be onto on the sections vanishing
at $0$ and $\infty$, and $\dbar s_p$ is not small.

\sssec{}
For the first defect, we find a finite-dimensional space $W$ and a
linear map $B$ from $W$ to the smooth $E$-valued $(0,1)$-forms such that
the map $(v,b)\mapsto Dv+mBb$, for $b\in W$, is onto
(\cref{rep:linear}). Here $m=m(p)$ is the function of
\cref{disks:cover}.

\sssec{}
Let us now explain how the bubbles cancel $\dbar s_p$ and produce the
term $mBb$. On the $i$-th disc we trivialize $E$ by parallel transport
along the radii from $c_i$. We write $(0,1)$-forms by their coefficients
of $\dd\bar\zeta$, where $\zeta=\zeta_{c_i}$. For $q$ in the fibre at
$c_i$, let $G_{q,b}$ be a bubble with value $\Phi(c_i,q)$ at $0$.
In the chart $\psi_{s_p(c_i)}$ we prescribe its derivative there to be
$\lambda_i$ times the value of $\alpha_\Phi(\cdot,q)-Bb$ at $c_i$
(\cref{rep:teeth-ssec}). We define
$\Psi(z,q,b)$ as $G_{q,b}(R_i^2/\zeta)$ on the core of the disc, as
$\Phi(z,q)$ off the discs, and by interpolation in between. Thus on the
core the sphere $\Psi(\cdot,v,b)$ is $G_{v(z),b}(R_i^2/\zeta)$. It may be far
from $s_p$ there, but $v$ is still a section of $E$. This sphere is
holomorphic as soon as
$$
Dv+\alpha_\Psi(\cdot,v,b)
=
0,
$$
where $\alpha_\Psi=\alpha_\Phi$ off the discs.

\sssec{}\label{solve:outline-limit}
For $q$ fixed in the radial frame, the integral of
$\alpha_\Psi-\alpha_\Phi$ against $\dd^2\zeta$ on the $i$-th disc is $-\pi R_i^2\lambda_i$ times the value of $\alpha_\Phi(\cdot,q)-Bb$
at $c_i$, up to a smaller term (\cref{rep:bubbles-ssec}). By
\eqref{rep:measure}, for $n$ large $\alpha_\Psi(\cdot,v,b)$ is therefore
close to
$$
\alpha_\Phi-m(\alpha_\Phi-Bb)
=
(1-m)\alpha_\Phi+mBb
$$
against smooth forms, though not in norm, where
$\alpha_\Phi=\alpha_\Phi(\cdot,v)$ (\cref{solve:contraction-ssec}). Thus
the bubbles produce the term $Bb$, but only with the factor $m$.

\sssec{}
We write the equation $Dv+\alpha_\Psi(\cdot,v,b)=0$ as
$$
(Dv+mBb)
+
(\alpha_\Psi(\cdot,v,b)-mBb)
=
0.
$$
The first term is an onto linear map in $(v,b)$, with a right inverse
$Q$. The second term, the error, is close against smooth forms to
$(1-m)\alpha_\Phi(\cdot,v)$, which is quadratic in $v$ since $s_p$ is
holomorphic wherever $m(p)\ne1$. Applying $Q$, which is compact with
values in a H\"older space, we obtain the same approximation in norm,
uniformly for $(v,b)$ in a small ball (\cref{solve:compact}). The error
is holomorphic in $(v,b)$, so Cauchy's estimate shows that
$(v,b)\mapsto-Q(\alpha_\Psi(\cdot,v,b)-mBb)$ is a contraction of a smaller
ball. Its fixed point solves the equation (\cref{solve:contraction}).

\ssec{The equation on the fixed bundle}\label{rep:equation}\label{solve:plan}

\sssec{}\label{solve:recall}
We use the notation of \cref{rep:data}. Recall in particular that
\eqref{rep:measure} holds uniformly in $(p,t)$ and that the curves $g_i$
stay in a fixed compact subset of $\ccM$. For $p$ near
$P_{\mathrm{hol}}:=\overline{\{m\ne1\}}$ the sphere $s_p$ is holomorphic
and very free. Over $A$ all the weights vanish.

We use the charts $\psi_y$ and the cutoff $\chi_R$ of
\cref{rep:addition,rep:pinch}. The core of a disc is $|\zeta|\le R/2$,
and $T_{p,t}$ is $s_p$ with the neutral bubbles $g_i(w^2)$ grafted on
the discs (\cref{rep:T}).

\sssec{Conventions}

A \emph{constant} is a number independent of $p$, of the grid, of $t$
and of the disc. We write $a\lesssim b$ if $a\le Cb$ for a constant $C$. We fix $\rho$ and an upper bound for the
radii in \cref{rep:teeth-ssec,rep:bubbles-ssec}, and $\rho_1$ in
\cref{solve:contraction}. By \eqref{rep:measure} the bound on the radii
holds for $n$ large, and $n$ is chosen last.

\sssec{}\label{rep:operators}\label{solve:constants}
We put $E_p=s_p^*T_X$ and let $D_p$ be the $(0,1)$-part of the pullback
of the Chern connection of $T_X$. We often omit $p$. A small section
$v$ of $E$ gives a map $z\mapsto\Phi(z,v(z))$, where
$$
\Phi(z,q)
:=
\psi_{s(z)}^{-1}(q)
$$
in the notation of \cref{rep:addition}. Thus $\Phi(z,0)=s(z)$ and
$\Phi$ is holomorphic in $q$.

\sssec{}\label{rep:Phi}\label{rep:Phi-uses}\label{solve:changes}
In a smooth frame we write $D=\dbar+\Theta$ and put
$$
\alpha_\Phi(z,q)
:=
(\partial_q\Phi)^{-1}\dbar_z\Phi-\Theta q,
$$
where $\dbar_z$ keeps $q$ fixed in this frame. The chain rule gives
\begin{equation}\label{solve:chain}
\dbar[\Phi(z,v(z))]
=
\partial_q\Phi(z,v(z))\bigl(Dv+\alpha_\Phi(z,v(z))\bigr).
\end{equation}
Thus $\alpha_\Phi$ is an intrinsic $E$-valued $(0,1)$-form,
holomorphic in $q$, with $\alpha_\Phi(\cdot,0)=\dbar s$. The nonlinear
term $\alpha_\Phi(z,v(z))$ involves no derivative of $v$. The same definition and formula apply to any map
$\Phi'(z,q)$ that is holomorphic in $q$, wherever $\partial_q\Phi'$ is
invertible.

\sssec{}\label{solve:quad-ssec}
For $p\in P_{\mathrm{hol}}$ we have
\begin{equation}\label{solve:quad}
|\alpha_\Phi(z,q)|
\lesssim
|q|^2.
\end{equation}
Indeed, in holomorphic coordinates on $X$ and the induced frame of $E$
we have $\Theta=0$ and $\Phi(z,q)=s(z)+q+O(|q|^2)$, smoothly in $z$,
since the centred charts have differential the identity. Applying
$\dbar_z$ gives the assertion, and the estimate is uniform by
compactness of the family in the smooth topology.

\ssec{The auxiliary variables}\label{rep:linear}\label{bg:ssec}
We want to solve an equation with principal part $D_p$, keeping the
values at $0$ and $\infty$. This operator need not be onto: for
$X=\Pone$ and $s(z)=\bar z^d$ with $d\ge1$ the bundle $s^*T_X$ has degree
$-2d$. We first make it surjective
by adding finitely many variables $b$. They enter through a term
$m(p)B_pb$, for the reason given in \cref{solve:outline-limit}.

\sssec{}\label{bg:spaces}\label{rep:spaces}\label{solve:needs}
A subscript $*$ means vanishing at $0$ and $\infty$. We use
$$
D_p
\colon
W^{1,4}_*(E_p)
\longrightarrow
\ccY_p
:=
L^4(\Omega^{0,1}E_p).
$$
Here $W^{1,4}$ consists of sections in $L^4$ with first weak
derivatives in $L^4$. We use the inclusions
$$
W^{1,4}
\hookrightarrow
C^{1/2}
\hookrightarrow
C^{1/4}
$$
into the indicated H\"older spaces. The norm of $C^a$ is
$\|v\|_\infty+[v]_a$. Here $[v]_a$ is the supremum of
$|v(x)-\tau v(y)|/d(x,y)^a$ over pairs of distinct, non-antipodal points of
the round sphere $\Pone$, where $\tau$ is the parallel transport in
$E_p$ along the shortest geodesic from $y$ to $x$, an isometry. The first inclusion is continuous by Morrey's
inequality \cite[\S5.6.2, Theorem~5]{Evans} in local frames. The second
inclusion is compact by Arzel\`a--Ascoli and the interpolation inequality
$[v]_{1/4}^2\le2\|v\|_\infty[v]_{1/2}$ for the H\"older seminorms.
We use $C^{1/4}$ to retain both compactness of this inclusion and
control of the oscillation of $v$ on each disc.

\sssec{}\label{rep:triv}
Locally in $p$, we identify the bundles $E_p$ by parallel transport for
the Chern connection along short geodesics in $X$. These identifications vary continuously in
the smooth topology in $z$. Hence the norms are locally uniformly
equivalent and the operators $D_p$ vary continuously in norm.

\sssec{}\label{rep:fredholm}
The operator $D_p$ of \cref{bg:spaces} is Fredholm by
\cite[Theorem~3.17]{Wendl}, since
the two point conditions cut out a closed subspace of finite
codimension. For $p\in P_{\mathrm{hol}}$ it is onto. Indeed, $D_p$ is then
the Dolbeault operator and
$$
H^1(\Pone,E_p(-0-\infty))
=
0.
$$
By the evaluation sequence, $H^1(\Pone,E_p)=0$ and global sections
surject onto the two fibres. Thus for a smooth right hand side we
can solve first and then subtract a holomorphic section to make the
solution vanish at $0$ and $\infty$. We conclude by density of smooth
forms and closedness of the range.

\begin{lemma}\label{rep:inverse}
There are a finite-dimensional Hermitian space $W$ and a continuous
family of complex linear maps $B_p$ from $W$ to smooth $E_p$-valued
$(0,1)$-forms such that
\begin{equation}\label{rep:augmented}
\begin{gathered}
\ccL_p
\colon
W^{1,4}_*(E_p)\oplus W
\longrightarrow
\ccY_p,
\\
(v,b)
\longmapsto
D_pv+m(p)B_pb
\end{gathered}
\end{equation}
admits complex linear right inverses $Q_p$ depending continuously on
$p$ in operator norm. With values in
$\ccX_p:=C^{1/4}_*(E_p)\oplus W$, with the maximum of the two norms, they
are compact and uniformly bounded.
\end{lemma}

\begin{proof}
By density, at each parameter we can choose finitely many smooth forms
spanning the cokernel of $D_p$. They still span it nearby, by openness
of surjectivity. We take the direct sum of these choices over a finite
cover of $P$, multiplying each by the corresponding member of a
partition of unity. This gives $W$ and $B_p$. Multiplying $B_p$ by $m(p)$
preserves surjectivity, since $D_p$ is onto wherever $m(p)\ne1$.

At a point $p_0$ we choose a right inverse $Q$ of $\ccL_{p_0}$, using a
closed complement of its finite-dimensional kernel. In the
identifications of \cref{rep:triv}, the operator
$Q(\ccL_pQ)^{-1}$ is a right inverse of $\ccL_p$ for $p$ near $p_0$. We
glue these right inverses by a partition of unity.
The last assertion follows from \cref{bg:spaces} and compactness of $P$.
\end{proof}

\ssec{The first jet of the bubble}\label{rep:teeth-ssec}
For each disc we construct bubbles $G_{q,b}$ whose value and derivative
at $0$ are prescribed in terms of a point $q$ of the fibre of $E$ at the
centre and of $b\in W$.

\sssec{}\label{solve:frame}\label{solve:d}\label{bub:rho}
We fix one disc, with centre $c$, radius $R$, weight $\lambda$ and
curve $g$, and we omit the index $i$. We use the coordinate
$\zeta=\zeta_c$ on the source and the chart $\psi_{s(c)}$ on the target,
and we trivialize $E$ on the disc by parallel transport along the radii
from $c$. The radii are round geodesics, so this is the transport used
for the seminorms of \cref{bg:spaces}. In this frame $\Theta(0)=0$
and $\Phi(0,q)=q$. Thus at the centre
$$
\begin{gathered}
\alpha_\Phi(0,q)
=
d(q)\,\dd\bar\zeta,
\\
d(q)
:=
\partial_{\bar\zeta}\Phi(0,q).
\end{gathered}
$$
The function $d$ is holomorphic, since $\Phi$ is holomorphic in $q$.
We write $(B_pb)|_c=B_{p,c}(b)\,\dd\bar\zeta$. The radial frames vary
continuously in the smooth topology on a fixed small disc, with
uniform bounds, since the $s_p$ and the rotations vary in compact
families. We use the maximum norm on pairs $(q,b)$, as in $\ccX_p$.

\begin{lemma}[Bubbles]\label{bub:teeth}
For some $\rho>0$ and $\|(q,b)\|\le4\rho$ there are very free
spheres $G_{q,b}$ with first jet in the target chart
\begin{equation}\label{disks:eq-beta}
\begin{gathered}
G_{q,b}(0)
=
q,
\\
G'_{q,b}(0)
=
\xi(q,b)
:=
\lambda\bigl(d(q)-B_{p,c}(b)\bigr).
\end{gathered}
\end{equation}
For $q=0$ and $b=0$ this is the derivative
$\lambda\,\partial_{\bar\zeta}s(c)$ of \cref{intro:cancel}.
For $\lambda=0$ we have $G_{0,0}(w)=g(w^2)$. The maps are jointly
holomorphic in $(q,b,w)$, continuous in the other data, and form a
relatively compact family in $\Mor(\Pone,X)^{\mathrm{vf}}$.
\end{lemma}

\begin{proof}
We put $G^0(w)=g(w^2)$. Since $g$ is very free,
$H^1(\Pone,(G^0)^*T_X(-2\cdot0))=0$. Thus restriction to $2\cdot0$
is smooth at $G^0$ by \cref{pre:criterion}. Hence this restriction has a
local holomorphic section $\mathcal J$, defined on the jets near that
of $G^0$, with $\mathcal J(0,0)=G^0$, and we can choose it depending
continuously on $G^0$. Indeed, $\Mor(\Pone,X)^{\mathrm{vf}}$ is a complex
manifold. On a relatively compact neighbourhood of the maps $G^0$ in
it, we take centred charts constructed as in \cref{rep:addition} and a
Hermitian metric. In the chart centred at $G^0$ we invert the jet map on the
orthogonal complement of the kernel of its differential at $G^0$. The inverse function theorem with parameters and
compactness give a continuous choice on a common neighbourhood of the
zero jets.

The derivative we want may be large. For a constant $C_{\mathcal J}$ we put
\begin{equation}\label{solve:scale}
G_{q,b}(w)
:=
\mathcal J\bigl(q,\xi(q,b)/(1+C_{\mathcal J}\lambda)\bigr)\bigl((1+C_{\mathcal J}\lambda)w\bigr).
\end{equation}
Since $|\xi|/(1+C_{\mathcal J}\lambda)\le|d(q)-B_{p,c}(b)|/C_{\mathcal J}$,
taking $\rho$ small and $C_{\mathcal J}$
large keeps the jets in a compact subset of the domain of $\mathcal J$.
The dilation restores the desired derivative and is the identity
at weight zero. Since $1\le1+C_{\mathcal J}\lambda\le1+C_{\mathcal J}\Lambda$, this proves the lemma
and gives uniform first derivative bounds in $(q,b,w)$ on smaller
balls for all $w\in\Pone$.
\end{proof}

\ssec{The contribution of one disc}\label{rep:bubbles-ssec}
We compute the change in $\alpha_\Phi$ upon grafting $G_{q,b}$.
In this computation $q$ and $b$ are held fixed in the radial frame.

\sssec{}\label{disks:Psi-def}
For $R$ small we define $\Psi(\zeta,q,b)$ as follows, with
$w=R^2/\zeta$. On the core we put $\Psi(\zeta,q,b)=G_{q,b}(w)$, with
$w=\infty$ at the centre, and off the disc we keep $\Psi=\Phi$. On the
annulus we put
\begin{equation}\label{disks:eq-Psi}
\Psi(\zeta,q,b)
=
(1-\chi_R)G_{q,b}(w)+\chi_R\Phi(\zeta,q)
\end{equation}
in the chart of \cref{solve:frame}. Both values are near $q$ since
$|w|\le2R$ there, and they lie in the domain of the chart for $\rho$
and $R$ small, uniformly in the data. Since $\Phi(\zeta,0)=s(\zeta)$, the map
$\Psi(\cdot,0,0)$ is the grafting of $G_{0,0}$ in the sense of
\cref{rep:pinch}.

\sssec{}\label{solve:core}
Off the disc we keep $\alpha_\Phi$. On the annulus we define
$\alpha_\Psi$ as in \cref{rep:Phi}, once $\partial_q\Psi$ is seen to be
invertible. On the core $\partial_qG_{q,b}$ may be singular, and we put
instead
$$
\alpha_\Psi
=
-\Theta q .
$$
Thus $Dv+\alpha_\Psi=\dbar v$ in the radial frame on the core.
Since $\Psi$ there is holomorphic in $(\zeta,q)$, \eqref{solve:chain}
still holds for $\Psi$. In particular, if $Dv+\alpha_\Psi$ vanishes,
then $\Psi(\cdot,v,b)$ is holomorphic.

\begin{lemma}\label{solve:moment}
For $R$ sufficiently small and $\|(q,b)\|\le2\rho$, the form
$\alpha_\Psi$ is well defined, uniformly bounded and holomorphic in
$(q,b)$. The map $\Psi$ is uniformly Lipschitz in $(q,b)$. Moreover
\begin{equation}\label{solve:residue}
\int_{|\zeta|\le R}
(\alpha_\Psi-\alpha_\Phi)_{\bar\zeta}\,\dd^2\zeta
=
-\pi R^2\xi(q,b)+O(R^3),
\end{equation}
where the subscript denotes the coefficient of $\dd\bar\zeta$.
\end{lemma}

\begin{proof}
On the annulus $|w|\le2R$, so in the target chart
\begin{equation}\label{solve:chartbounds}
\begin{gathered}
G_{q,b}(w)
=
q+O(R),
\\
\Phi(\zeta,q)
=
q+O(R).
\end{gathered}
\end{equation}
These hold for $\|(q,b)\|\le4\rho$. The remainders are still $O(R)$
after differentiation in $q$ for $\|(q,b)\|\le2\rho$, by Cauchy's
formula on balls of radius $\rho$. Hence
\begin{equation}\label{solve:invert}
\begin{gathered}
\partial_q\Psi
=
1+O(R),
\\
\partial_{\bar\zeta}\Psi
=
O(1).
\end{gathered}
\end{equation}
For the second estimate the derivative of the cutoff is $O(1/R)$
and multiplies a difference of order $R$. The same estimates hold
for $\Phi$ on the whole disc. This proves invertibility on the
annulus and the assertions about $\alpha_\Psi$. Indeed, the definitions
agree near the two circles: $\chi_R$ vanishes near $|\zeta|=R/2$, where
$\Psi=G_{q,b}(w)$ is holomorphic in $\zeta$ and both formulas give
$-\Theta q$, and $\chi_R$ equals one near $|\zeta|=R$. The
Lipschitz bound follows from \cref{bub:teeth}, including on the core.

In \eqref{solve:residue} the terms $-\Theta q$ cancel. Replacing
the inverse matrices by the identity costs $O(R^3)$ by
\eqref{solve:invert}. The remaining integral is
$$
\begin{aligned}
&\int_{R/2\le|\zeta|\le R}\partial_{\bar\zeta}\Psi\,\dd^2\zeta
-\int_{|\zeta|\le R}\partial_{\bar\zeta}\Phi\,\dd^2\zeta
\\
&\hspace{12mm}
=
-\frac1{2i}\oint_{|\zeta|=R/2}G_{q,b}(R^2/\zeta)\,\dd\zeta
=
-\pi R^2\xi(q,b).
\end{aligned}
$$
Indeed, the outer circles cancel by Stokes' formula. On the inner
circle, oriented counterclockwise, only the term
$\xi(q,b)R^2/\zeta$ of the Taylor expansion contributes.
\end{proof}

\ssec{Summing over the discs}\label{solve:contraction-ssec}
We now graft on all the discs at once, keeping $\Psi=\Phi$ off them. We
take $n$ so large that \cref{solve:moment} applies to every disc.

\sssec{}\label{solve:global}\label{solve:regular}
It suffices to solve
$$
D_pv+\alpha_\Psi(\cdot,v,b)
=
0
$$
with $v\in W^{1,4}_*(E_p)$ and $(v,b)$ small in $\ccX_p$. Indeed,
\eqref{solve:chain} for $\Psi$ holds also for $v\in W^{1,4}$ by
smooth approximation and the Sobolev chain rule
\cite[eq.~(2.18)]{Wendl}. Hence $z\mapsto\Psi(z,v(z),b)$ is weakly
holomorphic in target charts and thus holomorphic by Weyl's lemma
\cite[Lemma~2.72]{Wendl}. Its values at $0$ and $\infty$ are those of
$s_p$, since the discs avoid these points and $v$ vanishes there.

\sssec{}\label{solve:fixed-ssec}\label{solve:M3}
We write the equation as $\ccL_p(v,b)+\ccE(v,b)=0$, where
$$
\ccE(v,b)
:=
\alpha_\Psi(\cdot,v,b)-m(p)B_pb .
$$
We look for a fixed point of
\begin{equation}\label{solve:fixed}
(v,b)
\longmapsto
-Q_p\ccE(v,b)
\end{equation}
in $\ccX_p$. Such a point has $v\in W^{1,4}_*(E_p)$ and solves the
equation, by $\ccL_pQ_p=1$.

\sssec{}\label{solve:E0}
We put $\ccE_0(v,b):=(1-m(p))\alpha_\Phi(\cdot,v)$. It vanishes if
$m(p)=1$. Hence by \eqref{solve:quad} and \cref{rep:inverse},
\begin{equation}\label{solve:limbound}
\|Q_p\ccE_0(v,b)\|_{\ccX_p}
\lesssim
\|(v,b)\|^2 .
\end{equation}

\begin{lemma}\label{solve:compact}
We have
$$
\epsilon_n
:=
\sup_{p\in P,\ 0<t\le t_n}\ \sup_{\|(v,b)\|\le\rho}
\|Q_p(\ccE-\ccE_0)(v,b)\|_{\ccX_p}
\longrightarrow
0.
$$
\end{lemma}

\begin{proof}
The point is that \eqref{rep:measure} only gives convergence against
a fixed continuous function, whereas $v$ and $b$ may vary with $n$.

\sssec*{Step 1. Reduction to weak convergence}
Consider an arbitrary sequence of points $(p,t)$ with $0<t\le t_n$ and
of pairs $(v,b)$ with $\|(v,b)\|\le\rho$, indexed by $n\to\infty$. We
suppress $n$ on these data. It suffices to show that every such sequence
has a subsequence along which
$\|Q_p(\ccE-\ccE_0)(v,b)\|_{\ccX_p}$ tends to zero.
Passing to a subsequence, we may assume that $p$ converges to a point
$p_*$, and we use the identifications of \cref{rep:triv}. By
Arzel\`a--Ascoli we may also assume that $v$ converges uniformly and
that $b$ converges.

The forms $(\ccE-\ccE_0)(v,b)$ are bounded in $L^\infty$, by
\cref{solve:moment} on the discs and by compactness off them. We will
show that
\begin{equation}\label{solve:pairing}
\int_{\Pone}(\ccE-\ccE_0)(v,b)\wedge\omega
\longrightarrow
0
\end{equation}
for every smooth $E_{p_*}^*$-valued $(1,0)$-form $\omega$, transported
to $E_p^*$ by the dual identifications. It follows that
$(\ccE-\ccE_0)(v,b)$ tends weakly to zero in $L^4$, by density of smooth
forms in $L^{4/3}$.
Since $Q_p\to Q_{p_*}$ in operator norm and $Q_{p_*}$ is compact with
values in $\ccX_{p_*}$, the images tend to zero in norm.

\sssec*{Step 2. One disc}
We fix $\omega$ and write
$$
(\alpha_\Phi(\cdot,v)-B_pb)\wedge\omega
=
\Gamma_n\,\dd\nu .
$$
The functions $\Gamma_n$ converge uniformly, by the convergences of
Step~1. On one disc $\Delta$, in
the notation of \cref{solve:frame}, write
$\omega=\omega_\zeta\,\dd\zeta$. Then
$$
\Gamma_n(c)
=
2i\,\omega_\zeta(0)\bigl(d(v(c))-B_{p,c}(b)\bigr),
$$
since $\dd\bar\zeta\wedge\dd\zeta=2i\,\dd^2\zeta$ and the round density
at $\zeta=0$ is one.

We replace $v$ and $\omega_\zeta$ in the radial frame by their values
at $c$. They change by $O(R^{1/4})$ and $O(R)$
respectively. The $q$-derivatives of $\alpha_\Psi$ and $\alpha_\Phi$
are uniformly bounded on the $\rho$-ball by Cauchy's formula and
\cref{solve:moment}. Thus the integral below changes by at most a
constant times $R^2 R^{1/4}$. By \eqref{solve:residue} we get
\begin{equation}\label{solve:freeze}
\int_\Delta
\bigl(\alpha_\Psi(\cdot,v,b)-\alpha_\Phi(\cdot,v)\bigr)\wedge\omega
=
-\pi R^2\lambda\Gamma_n(c)+O_\omega(R^{2+1/4}),
\end{equation}
with a constant depending also on $\omega$.

\sssec*{Step 3. The sum over the discs}
Since the discs are disjoint and their round areas are
$\pi R_i^2/(1+R_i^2)$, we have
\begin{equation}\label{solve:mass}
\begin{gathered}
\sum_i R_i^2
\le
2,
\\
\sum_i R_i^{2+1/4}
\le
2\max_i R_i^{1/4}
\longrightarrow
0 .
\end{gathered}
\end{equation}
Since
$\ccE-\ccE_0=\alpha_\Psi-\alpha_\Phi+m(p)(\alpha_\Phi-B_pb)$, summing
\eqref{solve:freeze} gives
\begin{equation}\label{solve:weak}
\int_{\Pone}(\ccE-\ccE_0)(v,b)\wedge\omega
=
m(p)\int_{\Pone}\Gamma_n\,\dd\nu
-
\pi\sum_i R_i^2\lambda_i\Gamma_n(c_i)+o(1).
\end{equation}
By \eqref{solve:mass} and $\lambda_i\le\Lambda$, we can replace
$\Gamma_n$ in both terms by its uniform limit at a cost of $o(1)$.
Now \eqref{rep:measure} gives \eqref{solve:pairing}.
\end{proof}

\ssec{Conclusion of the proof}\label{solve:contraction}\label{solve:family-ssec}

\begin{proof}[Proof of \cref{lem:approximation}]
We use Cauchy's estimate to pass from a bound on the values of
\eqref{solve:fixed} to a bound on its derivative.

\sssec*{Step 1. The fixed point}\label{solve:fixedpoint}
Write $u=(v,b)$ and $H=-Q_p\ccE$. By \eqref{solve:limbound} and
\cref{solve:compact}, for $\|u\|\le\rho$ we have
$$
\|H(u)\|
\le
C\|u\|^2+\epsilon_n .
$$
Take $0<\rho_1<\rho/2$. For $\|u\|\le\rho_1$ and $\|e\|=1$, the function
$\tau\mapsto H(u+\tau e)$ is holomorphic for $|\tau|<\rho-\rho_1$.
Indeed, Cauchy's formula holds pointwise for $\ccE$ and hence in
$L^4$ by the uniform bound of \cref{solve:moment}, and we apply the
bounded complex linear map $Q_p$.

Cauchy's estimate on $|\tau|=\rho_1$ now bounds the derivative at zero by
$4C\rho_1+\epsilon_n/\rho_1$. We choose $\rho_1$ small and then $n$
large, so that this is at most $1/2$. Integrating along segments gives a contraction of
the closed $\rho_1$-ball into itself, since
$\ccE_0(0,0)=(1-m(p))\dbar s_p=0$ by \cref{disks:cover} and hence
$\|H(0)\|\le\epsilon_n\le\rho_1/2$.
Its fixed point satisfies
\begin{equation}\label{solve:small}
\|u\|
\le
2\|Q_p\ccE(0,0)\|
\le
2\epsilon_n .
\end{equation}

For fixed $n$ and $t>0$ all radii are positive. As $(p,t,u)$ varies,
the coefficients in $\ccE(u)$ vary continuously away from the
finitely many boundary circles of the limiting discs and cores.
Dominated convergence gives continuity in $L^4$, hence continuity
of $H$ in the local trivializations. The iterates starting at zero
converge uniformly, so the fixed point depends continuously on $(p,t)$.

\sssec*{Step 2. The holomorphic family}
For this fixed point put
$$
F_{p,t}(z)
:=
\Psi(z,v(z),b).
$$
By \cref{solve:global,solve:fixed-ssec} these maps are holomorphic.
They vary continuously, also at a moving centre since the argument
of the bubble is $[R^2:\zeta]$. We first decrease $(v,b)$ linearly to
zero and then decrease the weights to zero, keeping the discs fixed.
By \cref{bub:teeth} this gives the homotopy to $T_{p,t}$, preserving
the values at $0$ and $\infty$.

Over $A$ all weights already vanish, so $\Psi(\cdot,0,0)=T_{p,t}$.
Moreover $\ccE(0,0)$ is bounded and vanishes off the discs since $s_p$
is holomorphic. By \cref{solve:moment}, \eqref{solve:small} and
\cref{rep:inverse},
$$
\operatorname{dist}_{C^0}(F_{p,t},T_{p,t})
\lesssim
\|u\|
\lesssim
\|\ccE(0,0)\|_{L^4}
\lesssim
\Bigl(\sum_i R_i^2\Bigr)^{1/4}.
$$
This is \eqref{rep:boundary}, with the actual radii for each $t$.
\end{proof}

\end{document}